\RequirePackage{fix-cm}
\documentclass[preprint,12pt]{elsarticle}

\usepackage[margin=2cm]{geometry}
\usepackage[T1]{fontenc}
\usepackage{lmodern}
\usepackage[utf8]{inputenc}
\usepackage{amsmath,amssymb,amsthm}
\usepackage{mathtools}
\usepackage{mathrsfs}
\usepackage[shortlabels]{enumitem}
\usepackage{graphicx,booktabs}
\usepackage{array}
\usepackage{algorithm}
\usepackage[noend]{algpseudocode}
\usepackage{xcolor}
\usepackage[section]{placeins}
\usepackage[expansion=false]{microtype}
\usepackage[colorlinks=true,linkcolor=magenta,citecolor=blue,urlcolor=magenta]{hyperref}
\usepackage[capitalise,nameinlink]{cleveref}
\usepackage{float}
\usepackage{orcidlink}

\numberwithin{equation}{section}
\setlist[enumerate]{label=(\roman*),leftmargin=2.2em,itemsep=2pt,topsep=3pt}

\newtheoremstyle{upright}{6pt}{6pt}{\normalfont}{}{\bfseries}{.}{0.5em}{}
\theoremstyle{upright}
\newtheorem{theorem}{Theorem}[section]
\newtheorem{lemma}[theorem]{Lemma}
\newtheorem{proposition}[theorem]{Proposition}
\newtheorem{corollary}[theorem]{Corollary}
\newtheorem{definition}[theorem]{Definition}
\newtheorem{remark}[theorem]{Remark}
\renewenvironment{proof}[1][Proof]{\par\addvspace{3pt}\noindent #1.\ }{\hfill$\square$\par\addvspace{3pt}}

\crefname{theorem}{Theorem}{Theorems}
\crefname{proposition}{Proposition}{Propositions}
\crefname{lemma}{Lemma}{Lemmas}
\crefname{corollary}{Corollary}{Corollaries}
\crefname{definition}{Definition}{Definitions}
\crefname{remark}{Remark}{Remarks}
\crefname{section}{Section}{Sections}
\crefname{subsection}{Section}{Sections}
\crefname{appendix}{Appendix}{Appendices}
\crefname{table}{Table}{Tables}
\crefname{figure}{Fig.}{Figs.}
\crefname{algorithm}{Algorithm}{Algorithms}
\crefname{enumi}{}{}

\allowdisplaybreaks

\newcommand{\R}{\mathbb{R}}
\newcommand{\C}{\mathbb{C}}
\newcommand{\N}{\mathbb{N}}
\newcommand{\Fo}{\mathcal{F}}
\newcommand{\Lg}{\mathcal{L}}
\newcommand{\W}{\mathcal{W}}
\newcommand{\re}{\operatorname{Re}}
\newcommand{\im}{\operatorname{Im}}
\newcommand{\sgn}{\operatorname{sgn}}
\newcommand{\nrm}[1]{\lVert #1\rVert}
\newcommand{\hc}{\widehat{c}}
\newcommand{\hphi}{\widehat{\varphi}}
\newcommand{\hpsi}{\widehat{\psi}}
\newcommand{\he}{\widehat{e}}
\newcommand{\bA}{\mathbb{A}}
\newcommand{\kp}{\kappa_1^{+}}
\newcommand{\wP}{\varpi_{+}}
\newcommand{\wM}{\varpi_{-}}
\newcommand{\Cw}{C_{\varpi}}
\newcommand{\Cs}{C_{\sigma}}
\newcommand{\ws}{w_s}
\newcommand{\dd}{\,\mathrm{d}}
\newcommand{\Hs}{H^{s}(\R)}

\journal{Journal of Complexity}

\makeatletter
\newif\ifinappendix
\inappendixfalse
\def\@seccntformat#1{%
  \ifinappendix
    \ifnum\pdfstrcmp{#1}{section}=0 Appendix~\thesection.\quad\else\csname the#1\endcsname.\quad\fi
  \else
    \csname the#1\endcsname.\quad
  \fi
}
\g@addto@macro\appendix{%
  \inappendixtrue
  \gdef\thesection{\@Alph\c@section}%
  \gdef\theequation{\@Alph\c@section.\arabic{equation}}%
  \gdef\thetheorem{\@Alph\c@section.\arabic{theorem}}%
  \gdef\thetable{\@Alph\c@section.\arabic{table}}%
  \gdef\thefigure{\@Alph\c@section.\arabic{figure}}%
}
\makeatother

\biboptions{sort&compress}
\begin{document}

\begin{frontmatter}

\title{Landweber iteration with Nesterov acceleration for the sideways time-fractional advection--dispersion problem in a two-layer porous medium: certified bands and discrepancy-based stopping}

\author[a,c]{Duc Toan Truong\,\orcidlink{0000-0001-5562-621X}}
\ead{toan.truongduc@vlu.edu.vn}
\author[b,c]{Kiet Ho}
\ead{hoanhkiet@vlu.edu.vn}
\author[d]{Thanh Ngo Vo Ke}
\ead{nvk.thanh@hutech.edu.vn}
\author[e]{Le Thi Huong Que}
\ead{quelth@nau.edu.vn}
\author[f]{Tran Nhat Luan\,\orcidlink{0000-0002-1030-5540}\corref{cor1}}
\ead{luan.tn@vinuni.edu.vn}
\cortext[cor1]{Corresponding author.}

\address[a]{Laboratory for Chemical Computation and Modeling, Institute for Computational Science and Artificial Intelligence, Van Lang University, Ho Chi Minh City 70000, Vietnam}
\address[b]{Atomic Molecular and Optical Physics Research Group, Science and Technology Advanced Institute, Van Lang University, Ho Chi Minh City 70000, Vietnam}
\address[c]{Faculty of Applied Technology, Van Lang School of Technology, Van Lang University, Ho Chi Minh City 70000, Vietnam}
\address[d]{Institute of Engineering, HUTECH University, Ho Chi Minh City 70000, Vietnam}
\address[e]{Faculty of Information Technology, Nghe An University, Vinh City, Nghe An, 43000 Vietnam}
\address[f]{Center for Environmental Intelligence, VinUniversity, Hanoi 10000, Vietnam}

\begin{abstract}
We study the sideways problem for the time-fractional advection--dispersion equation in a two-layer porous medium: a concentration history measured inside the second layer is used to recover the upstream concentration and dispersive flux. After a temporal Fourier transform, the problem reduces to a spatial Cauchy problem for a first-order system with continuous interface state, closed by a Dirichlet-to-Neumann condition. An energy-flux identity shows that every temporal frequency is attenuated along the flow; hence the forward operator has unit norm, admitting the unit step size. For Landweber iteration and its Nesterov-accelerated variant, we derive certified pointwise bands for concentration and flux. The half-width at each step is data-free, equals the worst-case error over a Sobolev class, and remains valid when the stopping index is data-driven. At the discrepancy index, a residual-based band from the record shrinks at the order-optimal rate. With the discrepancy principle, a single stopping index yields order-optimal pointwise rates across both layers---H{\"o}lder--logarithmic away from the inlet and logarithmic at the inlet---matching a general lower bound. Up to logarithmic factors, the stopping index grows at most like $(\varrho/\delta)^2$ for Landweber iteration and like $\varrho/\delta$ for the accelerated variant with momentum parameter $\beta>1$, for noise level $\delta$ and prior bound $\varrho$. Under Gevrey smoothness, Landweber iteration shows no saturation. FFT-based algorithms are detailed.
\end{abstract}

\begin{keyword}
Landweber iteration \sep Nesterov acceleration \sep time-fractional advection--dispersion equation \sep certified error bands \sep order optimality
\MSC[2020] 65M32 \sep 35R30 \sep 35R11 \sep 65F22 \sep 47A52
\end{keyword}

\end{frontmatter}

\section{Introduction}\label{sec:intro}

\noindent Solute transport in heterogeneous aquifers and soils often departs from the Fickian picture: breakthrough curves show early arrivals and long power-law tails. Continuous-time random walks, in which the waiting time between jumps is random \cite{MontrollWeiss1965}, explained anomalous transit-time dispersion through heavy-tailed waiting times \cite{ScherMontroll1975} and became a systematic description of non-Fickian transport in geological formations \cite{Berkowitz2006}; field evidence includes the tracer test at the Macrodispersion Experiment site, whose plume kept most of its mass near the injection point \cite{AdamsGelhar1992}. Fractional derivatives describe these effects compactly. A space-fractional advection--dispersion equation was fitted to field data in \cite{Benson2000a}; heavy-tailed waiting times lead to a fractional time derivative \cite{MetzlerKlafter2000}, and a mobile/immobile model with power-law immobile residence times yields the time-fractional advection--dispersion equation, whose Caputo order $\alpha\in(0,1)$ is tied to the exponent of that law \cite{Schumer2003}. Temporal and spatial nonlocality and their field applications are reviewed in \cite{ZhangBensonReeves2009}, the time-fractional equation is analysed in \cite{LiuAnh2003,HuangLiu2005}, and background is given in \cite{Podlubny1999,MeerschaertSikorskii2011}.

\noindent Natural porous media are frequently stratified, and transport in layered media has been solved analytically and semi-analytically \cite{Leij1991,LeijvanGenuchten1995,RodrigoWorthy2016,Carr2020}; continuity of the concentration and of the porosity-weighted dispersive flux couples neighbouring layers. When the inlet concentration is inaccessible but a sensor records the concentration history at an interior point, determining the upstream concentration and flux is a sideways problem, the transport analogue of the sideways heat equation \cite{Carasso1982,Elden1987,SeidmanElden1990,HaoReinhardt1997}. It is severely ill-posed, since temporal frequencies are damped exponentially between the inlet and the sensor. For a single layer, mollification \cite{Murio2007}, spectral regularization \cite{ZhengWei2010}, a modified equation \cite{ZhengWei2011}, optimal filtering \cite{ZhaoLiu2016} and filter regularization \cite{LiuFeng2019} have been proposed for fractional models. For the two-layer time-fractional advection--dispersion equation, a filter method with error estimates for the first-layer concentration under a priori assumptions of Gevrey type was given in \cite{Quan2021}. To the best of our knowledge, iterative regularization has not yet been studied for this model.

\noindent Landweber \cite{Landweber1951} proposed the iteration $\varphi_{k+1}=\varphi_k+\omega T^*(\psi-T\varphi_k)$ for Fredholm equations of the first kind, and Fridman \cite{Fridman1956} studied it independently; the theory is developed in \cite{VainikkoVeretennikov1986,EHN1996,Kirsch2021}. Its strengths suit the present problem: every step needs one forward and one adjoint application, both well posed, so no ill-conditioned system is solved; the iteration index is the regularization parameter (semi-convergence); Morozov's discrepancy principle \cite{Morozov1966} stops it using the noise level alone; and, since the residual polynomials $(1-\lambda)^k$ have infinite qualification, it is order-optimal with this principle under H\"older source conditions of every order, whereas Tikhonov regularization saturates \cite{EHN1996}. Rates under logarithmic and general source conditions were obtained in \cite{Hohage2000,MathePereverzev2003}, and the iteration extends to nonlinear problems \cite{HankeNeubauerScherzer1995,KNS2008} and to Hilbert scales \cite{Neubauer2000,EggerNeubauer2005}. Iterative schemes for Cauchy and sideways problems include the alternating method of \cite{KozlovMazyaFomin1991} for elliptic Cauchy problems and a modified Landweber iteration for sideways parabolic equations with a priori and a posteriori stopping and $L^2$ error bounds \cite{LiuDeng2011}; for fractional models, Landweber iteration was used for source identification \cite{Yang2017} and a Nesterov-accelerated iteration for a backward problem \cite{ZhangZhangGuo2025}. The price of simplicity is the number of iterations: under a H\"older source condition of order $\mu$ the discrepancy principle stops after at most $O(\delta^{-2/(2\mu+1)})$ steps \cite{EHN1996}, and here the bound grows almost like $\delta^{-2}$ (Theorem~\ref{thm:dp}). Semi-iterative $\nu$-methods \cite{Brakhage1987,Hanke1991} reduce the count to about its square root, and so does Nesterov's momentum \cite{Nesterov1983} with weight $(k-1)/(k+\beta)$ \cite{ChambolleDossal2015,SuBoydCandes2016}. For linear ill-posed problems, Neubauer \cite{Neubauer2017} proved optimal a priori rates in a range of smoothness and suboptimal rates with the discrepancy principle; two-point gradient methods were analysed in \cite{HubmerRamlau2017}; Kindermann \cite{Kindermann2021} obtained optimal-order rates for a priori stopping and for the discrepancy principle in ranges determined by $\beta$; and a cheaper discrepancy principle was analysed in \cite{LiuHuangJin2025}. Pointwise certified bands at every step, order-optimal pointwise rates under the discrepancy principle, and an analysis of Nesterov acceleration for sideways problems in layered media do not seem to be available.

\noindent Pointwise bands are the natural output here. The inlet history and the flux are never measured, and a reconstruction by itself carries no information on its distance to the truth. The bands below certify, from the record and an a priori bound $\varrho$ on the inlet, an interval $c_k(x,t)\pm\Delta_k(x)$ that contains the true concentration at every depth $x$ and time $t$. Consequently, decisions such as the exceedance of a regulatory threshold become verifiable: if the lower end of the band exceeds the threshold, the exceedance is certain. Since $\Delta_k(x)$ does not depend on the data, it can be evaluated before measuring; hence it shows which sensor accuracy $\delta$ is needed for a prescribed accuracy at a given depth. Since $\Delta_k(x)$ is the exact worst case of the $k$th iterate, no smaller data-independent half-width is valid for that iterate; a narrower band must use the record itself, as the residual-based band of Theorem~\ref{thm:band}\,(iv) does.

\noindent The contributions are as follows.
\begin{enumerate}
\item A formulation as a Cauchy problem in $x$ for a first-order system with a state that is continuous across the interface and a Dirichlet-to-Neumann condition at the sensor; an energy-flux identity (Lemma~\ref{lem:energy}) shows that every temporal frequency is attenuated along the flow, so that $\nrm{T}=1$ and the unit step size is admissible.
\item Certified pointwise bands for concentration and flux at every step of both iterations (Theorem~\ref{thm:band}), with a data-free half-width equal to the exact worst-case error of the step and valid for every data-driven stopping index; a residual-based band shrinks at the order-optimal rate at the discrepancy index (Theorem~\ref{thm:dp}\,(iv)), whereas the data-free half-width need not (Remark~\ref{rem:dphyp}).
\item Order-optimal pointwise rates $\varrho^{1-\theta(x)}\delta^{\theta(x)}$, times a power of $\Lg=\ln(\varrho/\delta)$, in both layers and logarithmic rates at the inlet, with one depth-independent discrepancy index (Theorem~\ref{thm:dp}) and a lower bound for every method (Theorem~\ref{thm:lower}); the index is bounded by $C(\varrho/\delta)^2\Lg^{-4s/\alpha}$ for Landweber iteration and by $C(\varrho/\delta)\Lg^{-2s/\alpha}$ for the accelerated iteration with $\beta>1$.
\item Under Gevrey-type smoothness, the order-optimal rate $\varrho^{(1-\theta)/(2\mu+1)}\delta^{(2\mu+\theta)/(2\mu+1)}$, up to a logarithmic factor, for Landweber iteration and every Gevrey order $\mu>0$, and for the accelerated iteration in a range determined by $\beta$ (Proposition~\ref{prop:gevrey}).
\item An FFT-based algorithm for both iterations with a closed-form Landweber branch (Section~\ref{sec:alg}) and numerical experiments (Section~\ref{sec:num}).
\end{enumerate}

\noindent {\textbf{Organization:}} Sections~\ref{sec:model}--\ref{sec:rates} contain the model, the iterations, the bands and the rates, Sections~\ref{sec:num}--\ref{sec:concl} the numerics and conclusions, and Appendices~\ref{app:A}--\ref{app:C} the remaining proofs and implementation details.

\section{The model as a Cauchy problem for a first-order system}\label{sec:model}

\subsection{Equations and frequency-domain solutions}

\noindent Let $0<\ell<L$. The medium consists of a finite layer $0<x<\ell$ (layer~1) followed by a semi-infinite layer $x>\ell$ (layer~2); in layer $j\in\{1,2\}$ the dispersion coefficient is $d_j>0$, the pore velocity is $v_j>0$ and the porosity is $n_j>0$, and we put $n_*:=n_2/n_1$. The concentration $c(x,t)$ satisfies
\begin{align}
&\partial_t^\alpha c+v_j\,\partial_x c=d_j\,\partial_x^2 c, && x \text{ in layer } j,\ t>0, \label{eq:pde}\\
&c(\ell^-,t)=c(\ell^+,t),\qquad n_1\partial_x c(\ell^-,t)=n_2\partial_x c(\ell^+,t), && t>0, \label{eq:interface}\\
&c(x,0)=0,\qquad \sup_{x\ge\ell}\nrm{c(x,\cdot)}<\infty, && \label{eq:initial}\\
&c(L,t)=\psi(t), && t>0. \label{eq:record}
\end{align}
Here $\nrm{\cdot}$ denotes the $L^2(\R)$-norm in time, and $\partial_t^\alpha$ denotes the Caputo fractional derivative of order $\alpha\in(0,1)$,
\[
\partial_t^\alpha c(x,t)=\frac{1}{\Gamma(1-\alpha)}\int_0^t (t-r)^{-\alpha}\,\partial_r c(x,r)\dd r .
\]
The sensor is at $x=L$ in the second layer, and the inlet history $\varphi(t):=c(0,t)$ is unknown. Given a noisy record $\psi^\delta\in L^2(\R)$ with $\nrm{\psi^\delta-\psi}\le\delta$, the sideways problem is to recover $c(x,t)$ and $\partial_x c(x,t)$ for $0\le x<L$ and $t\in\R$.

\noindent We write $\widehat w(\eta)=(\Fo w)(\eta)=(2\pi)^{-1/2}\int_\R w(t)e^{-i\eta t}\dd t$, extended to a unitary operator on $L^2(\R)$, and $\nrm{w}_{\Hs}^2=\int_\R(1+\eta^2)^s|\widehat w(\eta)|^2\dd\eta$ for $s\ge0$. All functions of time are set to zero for $t<0$; for causal functions that are regular enough for the Caputo derivative to be transformed, one has $\Fo[\partial_t^\alpha w](\eta)=z(\eta)\widehat w(\eta)$ with
\begin{equation}\label{eq:z}
z(\eta):=(i\eta)^\alpha=|\eta|^\alpha e^{i\sgn(\eta)\alpha\pi/2},\qquad u=u(\eta):=|\eta|^{\alpha/2}.
\end{equation}
The variable $u$, with $|z(\eta)|=u^2$, is the natural frequency scale of the problem.

\begin{definition}\label{def:sol}
Let $\psi\in L^2(\R)$. A map $x\mapsto c(x,\cdot)$ from $[0,\infty)$ to $L^2(\R)$ is a \emph{frequency-domain solution with record $\psi$} provided that $\sup_{x\ge\ell}\nrm{c(x,\cdot)}<\infty$ and the transforms $\Fo[c(x,\cdot)]$ admit representatives $\hc(x,\eta)$ with the following property: for a.e.\ $\eta\in\R$, the function $x\mapsto\hc(x,\eta)$ is continuous on $[0,\infty)$, twice continuously differentiable on $[0,\ell]$ and on $[\ell,\infty)$ (with one-sided derivatives at $x=\ell$), and
\begin{equation}\label{eq:odes}
d_j\,\partial_x^2\hc-v_j\,\partial_x\hc-z(\eta)\,\hc=0\ \text{ in layer } j,\quad n_1\partial_x\hc(\ell^-,\eta)=n_2\partial_x\hc(\ell^+,\eta),\quad \hc(L,\eta)=\hpsi(\eta).
\end{equation}
\end{definition}

\begin{remark}\label{rem:causal}
Physical (causal, sufficiently regular) solutions of \eqref{eq:pde}--\eqref{eq:record} satisfy Definition~\ref{def:sol}, which also admits non-causal functions. Hence all upper bounds below hold for physical solutions, whereas exactness (Theorem~\ref{thm:band}\,(ii)) and the lower bounds (Theorem~\ref{thm:lower}) refer to the larger class; whether causal solutions realise the same worst cases is not addressed.
\end{remark}

\subsection{State vector, Dirichlet-to-Neumann condition and propagator}

\noindent Fix $\eta\in\R$ and write $\hc(x)=\hc(x,\eta)$. In layer $j$ we introduce the state vector $Y(x):=\big(\hc(x),\,n_j\partial_x\hc(x)\big)^{\mathsf T}$. Then \eqref{eq:odes} is equivalent to the first-order system
\begin{equation}\label{eq:system}
Y'(x)=\bA_j(\eta)\,Y(x)\quad\text{in layer } j,\qquad
\bA_j(\eta)=\begin{pmatrix}0 & 1/n_j\\[2pt] n_j z(\eta)/d_j & v_j/d_j\end{pmatrix}.
\end{equation}
The interface conditions in \eqref{eq:odes} state precisely that $Y$ is continuous at $x=\ell$; hence no interface condition remains to be imposed. With the principal square root we put, for $j=1,2$,
\begin{equation}\label{eq:roots}
\Xi_j(\eta):=\sqrt{v_j^2+4d_jz(\eta)},\qquad \kappa_j:=\frac{\Xi_j-v_j}{2d_j},\qquad \kappa_j^+:=\kappa_j+\frac{v_j}{d_j}=\frac{\Xi_j+v_j}{2d_j},
\end{equation}
\begin{equation}\label{eq:varpi}
\varpi(\eta):=\frac{v_1+2d_1n_*\kappa_2(\eta)}{\Xi_1(\eta)},\qquad \varpi_\pm:=\frac{1\pm\varpi}{2}.
\end{equation}
Since $\re z(\eta)=|\eta|^\alpha\cos(\alpha\pi/2)\ge0$, the number $v_j^2+4d_jz$ lies in the half-plane $\re\ge v_j^2>0$; therefore $\Xi_j$ is well defined and $\re\Xi_j>0$. The numbers $-\kappa_j$ and $\kappa_j^+$ are the roots of $d_j\lambda^2-v_j\lambda-z=0$; consequently they are the eigenvalues of $\bA_j(\eta)$, with eigenvectors $e_j(\lambda)=(1,n_j\lambda)^{\mathsf T}$, and they are distinct because $\kappa_j+\kappa_j^+=\Xi_j/d_j\neq0$.

\begin{proposition}\label{prop:repr}
Let $\psi\in L^2(\R)$ and let $c$ be a frequency-domain solution with record $\psi$. Then, for almost every $\eta\in\R$, the following statements hold.
\begin{enumerate}
\item (Dirichlet-to-Neumann condition at the sensor) $Y(L,\eta)=\hpsi(\eta)\,\big(1,-n_2\kappa_2(\eta)\big)^{\mathsf T}$, that is, $\partial_x\hc(L,\eta)=-\kappa_2(\eta)\hpsi(\eta)$.
\item $\hc(x,\eta)=P(x,\eta)\hpsi(\eta)$ for all $x\ge0$, where the propagator $P$ is given by
\begin{equation}\label{eq:P}
P(x,\eta)=\begin{cases}
e^{\kappa_2(L-\ell)}\Big[\wP\,e^{\kappa_1(\ell-x)}+\wM\,e^{-\kp(\ell-x)}\Big], & 0\le x\le\ell,\\[4pt]
e^{\kappa_2(L-x)}, & x\ge\ell .
\end{cases}
\end{equation}
\item There is at most one frequency-domain solution with record $\psi$.
\end{enumerate}
Moreover, $P(\cdot,\eta)$ is continuous on $[0,\infty)$ and smooth on each layer, $P(L,\eta)=1$, $P(x,0)=1$ and $P(x,-\eta)=\overline{P(x,\eta)}$. Its derivative is
\begin{equation}\label{eq:dP}
\partial_xP(x,\eta)=\begin{cases}
-e^{\kappa_2(L-\ell)}\Big[\kappa_1\wP\,e^{\kappa_1(\ell-x)}-\kp\wM\,e^{-\kp(\ell-x)}\Big], & 0\le x\le\ell,\\[4pt]
-\kappa_2\,P(x,\eta), & x>\ell,
\end{cases}
\end{equation}
where at $x=\ell$ the left derivative is meant; the interface condition gives $\partial_xP(\ell^-,\eta)=-n_*\kappa_2P(\ell,\eta)$.
\end{proposition}

\begin{proof}
\emph{The second layer.} On $[\ell,\infty)$ one has $Y(x)=a_-e^{-\kappa_2(x-L)}e_2(-\kappa_2)+a_+e^{\kappa_2^+(x-L)}e_2(\kappa_2^+)$, where $a_\pm(\eta)$ are measurable as linear combinations of $\hc(L,\cdot)$ and of $\partial_x\hc(L,\cdot)$, a pointwise limit of difference quotients. Since $\re\kappa_2\ge0$ and $\re\kappa_2^+\ge v_2/d_2$ (Lemma~\ref{lem:roots}), $|\hc(x,\eta)|\to\infty$ as $x\to\infty$ wherever $a_+(\eta)\ne0$, and Fatou's lemma along $x_m=L+m$ would give $\liminf_m\nrm{c(x_m,\cdot)}=\infty$, contradicting \eqref{eq:initial}; hence $a_+=0$ a.e., and $\hc(L)=\hpsi$ gives $a_-=\hpsi$. This proves (i) and the formula \eqref{eq:P} for $x\ge\ell$.

\noindent\emph{The first layer.} Since $Y$ is continuous at $\ell$, one has $Y(\ell)={\hpsi}\,e^{\kappa_2(L-\ell)}(1,-n_2\kappa_2)^{\mathsf T}$, and $Y$ solves $Y'=\bA_1Y$ on $[0,\ell]$; this Cauchy problem has exactly one solution. We expand the initial vector in the eigenbasis of $\bA_1$. The identity
\[
\kappa_1\wP-\kp\wM=\frac{\kappa_1-\kp}{2}+\varpi\,\frac{\kappa_1+\kp}{2}=-\frac{v_1}{2d_1}+\frac{v_1+2d_1n_*\kappa_2}{2d_1}=n_*\kappa_2
\]
together with $\wP+\wM=1$ shows that $(1,-n_2\kappa_2)^{\mathsf T}=\wP\,e_1(-\kappa_1)+\wM\,e_1(\kp)$. Therefore
\[
Y(x)={\hpsi}\,e^{\kappa_2(L-\ell)}\Big[\wP\,e^{-\kappa_1(x-\ell)}e_1(-\kappa_1)+\wM\,e^{\kp(x-\ell)}e_1(\kp)\Big],\qquad 0\le x\le\ell .
\]
The first component of this identity is \eqref{eq:P}, and the second component, divided by $n_1$, is \eqref{eq:dP}. Every step is forced by the data, which proves (iii). The relation $\partial_xP(\ell^-)=-n_*\kappa_2P(\ell)$ is the identity displayed above, because $P(\ell,\eta)=e^{\kappa_2(L-\ell)}$.

\noindent\emph{Remaining properties.} For $\eta=0$ one has $\kappa_j=0$, $\varpi=1$ and $\wM=0$; hence $P(x,0)=1$. Since $z(-\eta)=\overline{z(\eta)}$ and $\sqrt{\bar w}=\overline{\sqrt w}$ on the right half-plane, all quantities in \eqref{eq:roots}--\eqref{eq:varpi}, and therefore $P$, are conjugated when $\eta$ is replaced by $-\eta$.
\end{proof}

\noindent In exponential form, \eqref{eq:P} coincides with the solution formula of \cite{Quan2021}. It separates the mode $\wP e^{\kappa_1(\ell-x)}$, which grows upstream at the rate $\re\kappa_1\approx\gamma_1u$ and carries the ill-posedness, from the mode $\wM e^{-\kp(\ell-x)}$, which is damped upstream.

\subsection{Energy flux and attenuation}

\begin{lemma}\label{lem:energy}
Let $\eta\in\R$, put $\hc(x):=P(x,\eta)$ for $x\ge0$ and define the energy flux
\[
F(x):=\re\big(\overline{Y_1(x)}\,Y_2(x)\big)=n_j\,\re\big(\overline{\hc(x)}\,\partial_x\hc(x)\big),\quad x \text{ in layer } j .
\]
Then the following statements hold.
\begin{enumerate}
\item $F$ is continuous on $[0,\infty)$, and $F(x)\le0$ for every $x\ge0$.
\item The function $x\mapsto|P(x,\eta)|$ is nonincreasing on $[0,\infty)$; in particular, $|P(x,\eta)|\ge1$ for $0\le x\le L$ and $|P(x,\eta)|\le1$ for $x\ge L$.
\item $P(0,\eta)\neq0$, and $\sigma(\eta):=1/|P(0,\eta)|$ satisfies $0<\sigma(\eta)\le1=\sigma(0)$.
\item $Q(x,\eta):=P(x,\eta)/P(0,\eta)$ satisfies $|Q(x,\eta)|\le1$ for every $x\ge0$.
\end{enumerate}
\end{lemma}

\begin{proof}
(i) The function $F$ is continuous because $Y$ is continuous. In the second layer one has $\partial_x\hc=-\kappa_2\hc$; hence $F=-n_2\re\kappa_2\,|\hc|^2$. Moreover, $(\re\Xi_2)^2-(\im\Xi_2)^2=\re\Xi_2^2=v_2^2+4d_2\re z\ge v_2^2$, which together with $\re\Xi_2>0$ gives $\re\Xi_2\ge v_2$; therefore $\re\kappa_2\ge0$, and it follows that $F\le0$ on $[\ell,\infty)$. In the first layer, $d_1\hc''=v_1\hc'+z\hc$, and differentiation of $F=n_1\re(\overline{\hc}\,\hc')$ yields
\[
F'=n_1|\hc'|^2+n_1\re\big(\overline{\hc}\,\hc''\big)=n_1|\hc'|^2+\frac{v_1}{d_1}F+\frac{n_1}{d_1}\re z\,|\hc|^2 .
\]
Since $\re z\ge0$, we obtain $\big(e^{-v_1x/d_1}F\big)'=e^{-v_1x/d_1}\big(n_1|\hc'|^2+n_1d_1^{-1}\re z\,|\hc|^2\big)\ge0$ on $[0,\ell]$. Consequently $e^{-v_1x/d_1}F(x)\le e^{-v_1\ell/d_1}F(\ell)\le0$ for $0\le x\le\ell$, where the last inequality is the result for the second layer combined with the continuity of $F$.

\noindent (ii) On each layer, $\partial_x|\hc|^2=2\re(\overline{\hc}\,\partial_x\hc)=2F/n_j\le0$. Since $|\hc|$ is continuous on $[0,\infty)$, it is nonincreasing there; together with $P(L,\eta)=1$ this gives the two inequalities.

\noindent (iii) and (iv) follow from (ii), since $|P(0,\eta)|\ge|P(x,\eta)|$ for $x\ge0$, $|P(0,\eta)|\ge1$ and $P(0,0)=1$.
\end{proof}

\noindent Since $F=\tfrac12 n_j\,\partial_x|\hc|^2$, the lemma states that the amplitude of every temporal frequency decreases along the flow: the column acts as a passive filter. The bound $|Q|\le1$ holds for all parameter values and is used for low frequencies, where exponential bounds are not sharp.

\subsection{Bounds on the propagator}

\noindent We introduce the constants
\begin{equation}\label{eq:gammaG}
\gamma_j:=\frac{\cos(\alpha\pi/4)}{\sqrt{d_j}},\qquad
G(x):=\begin{cases}\gamma_1(\ell-x)+\gamma_2(L-\ell), & 0\le x\le\ell,\\ \gamma_2(L-x), & \ell\le x\le L,\end{cases}\qquad G_0:=G(0),
\end{equation}
\begin{equation}\label{eq:theta}
\theta(x):=1-\frac{G(x)}{G_0}=\begin{cases}\dfrac{x}{\ell+(L-\ell)\sqrt{d_1/d_2}}, & 0\le x\le\ell,\\[10pt] \dfrac{\ell+(x-\ell)\sqrt{d_1/d_2}}{\ell+(L-\ell)\sqrt{d_1/d_2}}, & \ell\le x\le L,\end{cases}
\end{equation}
\begin{equation}\label{eq:consts}
\Upsilon:=\frac{\ell v_1}{2d_1}+\frac{(L-\ell)v_2}{2d_2},\quad \chi_0:=1-e^{-v_1\ell/d_1},\quad \Cw:=2+n_*\sqrt{d_1/d_2},\quad \Cs:=\frac{2e^{\Upsilon}}{\chi_0}.
\end{equation}
The exponent $\theta$ increases from $\theta(0)=0$ to $\theta(L)=1$ and does not depend on $\alpha$. The flux symbol is $Q_1(x,\eta):=\partial_xP(x,\eta)/P(0,\eta)$, with the left derivative at $x=\ell$.

\begin{lemma}\label{lem:roots}
Let $\eta\in\R$, $u=|\eta|^{\alpha/2}$ and $j\in\{1,2\}$. Then the following statements hold.
\begin{enumerate}
\item $\max\{0,\ \gamma_ju-v_j/(2d_j)\}\le\re\kappa_j(\eta)\le\gamma_ju$.
\item $|\kappa_j(\eta)|\le u/\sqrt{d_j}$, $\ |\Xi_j(\eta)|\ge\max\{v_j,2\sqrt{d_j}\,u\}$ and $\re\Xi_j(\eta)\ge v_j$; in particular $\re\kappa_j^+\ge v_j/d_j$.
\item $\re\varpi(\eta)>0$ and $|\varpi(\eta)|\le1+n_*\sqrt{d_1/d_2}$; consequently $|\wM|\le|\wP|\le\Cw/2$ and $|\wP|\ge\re\wP>1/2$.
\end{enumerate}
\end{lemma}

\begin{lemma}\label{lem:growth}
Let $\eta\in\R$ and $u=|\eta|^{\alpha/2}$. Then the following statements hold.
\begin{enumerate}
\item $\tfrac12\chi_0e^{-\Upsilon}e^{G_0u}\le|P(0,\eta)|\le\Cw e^{G_0u}$; equivalently, $\Cw^{-1}e^{-G_0u}\le\sigma(\eta)\le\min\{1,\Cs e^{-G_0u}\}$.
\item For $0\le x\le L$: $|P(x,\eta)|\le\Cw e^{G(x)u}$ and $|Q(x,\eta)|\le\min\{1,\Cs e^{-\theta(x)G_0u}\}$.
\item For $0\le x<L$: $|Q(x,\eta)|\ge c_Q(x)\,e^{-\theta(x)G_0u}$, where $c_Q(x)=\tfrac12\big(1-e^{-v_1(\ell-x)/d_1}\big)$ for $x<\ell$ and $c_Q(x)=\Cw^{-1}$ for $\ell\le x<L$.
\item For $0\le x\le L$: $|\partial_xP(x,\eta)|\le C_1(1+u)e^{G(x)u}$ and $|Q_1(x,\eta)|\le C_2(1+u)e^{-\theta(x)G_0u}$, where $C_1:=\Cw\big(d_1^{-1/2}+d_2^{-1/2}+v_1/d_1\big)$ and $C_2:=\Cs\big(d_1^{-1/2}+d_2^{-1/2}+v_1/d_1\big)$.
\item For every $x\in[0,L)$ there are $u_1(x)\ge1$ and $c_1(x)>0$ such that $|Q_1(x,\eta)|\ge c_1(x)\,u\,e^{-\theta(x)G_0u}$ whenever $u\ge u_1(x)$.
\end{enumerate}
\end{lemma}

\noindent The proofs of Lemmas~\ref{lem:roots} and \ref{lem:growth} are given in Appendix~\ref{app:A}. The constant $c_Q(x)$ and the threshold $u_1(x)$ degenerate as $x\uparrow\ell$; this affects only the lower bounds and is an artefact of the estimate of the damped mode. The factor $\cos(\alpha\pi/4)$ in $\gamma_j$ is sharp, since $\re\kappa_j=\gamma_ju+O(1)$ by Lemma~\ref{lem:roots}\,(i).

\subsection{The forward operator}

\noindent The inlet-to-record operator $T:L^2(\R)\to L^2(\R)$ is defined by $\widehat{T\varphi}=\hphi/P(0,\cdot)$, and we write $(Rw)(t):=w(-t)$ for the time reversal.

\begin{corollary}\label{cor:T}
The following statements hold.
\begin{enumerate}
\item $T$ is bounded with $\nrm{T}=1$, injective, with dense range, and $T^{-1}$ is unbounded.
\item $T^*=RTR$; thus the adjoint is the forward problem applied to the time-reversed signal, and it is well posed.
\item For $\varphi\in L^2(\R)$, the family $c_\varphi(x,\cdot):=\Fo^{-1}[Q(x,\cdot)\hphi]$, $x\ge0$, is the unique frequency-domain solution with record $T\varphi$, it satisfies $c_\varphi(0,\cdot)=\varphi$, and $\nrm{c_\varphi(x,\cdot)}\le\nrm{\varphi}$ for every $x\ge0$.
\item A record $\psi\in L^2(\R)$ belongs to a frequency-domain solution if and only if $P(0,\cdot)\hpsi\in L^2(\R)$.
\end{enumerate}
\end{corollary}

\begin{proof}
(i) The symbol of $T$ has modulus $\sigma$, which is continuous, satisfies $0<\sigma\le1$ by Lemma~\ref{lem:energy}\,(iii) and attains $1$ at $\eta=0$; hence $\nrm{T}=\sup\sigma=1$ and $T$ is injective. The adjoint has the symbol $\overline{1/P(0,\cdot)}$, which vanishes nowhere; therefore $T^*$ is injective and the range of $T$ is dense. Lemma~\ref{lem:growth}\,(i) gives $\sigma(\eta)\le\Cs e^{-G_0u}\to0$ as $|\eta|\to\infty$; consequently $T^{-1}$ is unbounded.

\noindent (ii) Since $\widehat{Rw}(\eta)=\widehat w(-\eta)$ and $P(0,-\eta)=\overline{P(0,\eta)}$, one has $\widehat{RTRw}=\widehat w\big/\overline{P(0,\cdot)}$, the symbol of $T^*$.

\noindent (iii) Lemma~\ref{lem:energy}\,(iv) gives $|Q(x,\eta)\hphi(\eta)|\le|\hphi(\eta)|$; hence $c_\varphi(x,\cdot)\in L^2(\R)$ with $\nrm{c_\varphi(x,\cdot)}\le\nrm{\varphi}$. For every $\eta$, the function $x\mapsto Q(x,\eta)\hphi(\eta)=P(x,\eta)\,\widehat{T\varphi}(\eta)$ solves \eqref{eq:odes} with record $T\varphi$, because $P(\cdot,\eta)$ does. Uniqueness follows from Proposition~\ref{prop:repr}\,(iii).

\noindent (iv) Necessity follows from $\Fo[c(0,\cdot)]=P(0,\cdot)\hpsi$ (Proposition~\ref{prop:repr}); conversely, $\varphi:=\Fo^{-1}[P(0,\cdot)\hpsi]$ satisfies $T\varphi=\psi$, and (iii) applies.
\end{proof}

\noindent Thus the sideways problem is the ill-posed equation $T\varphi=\psi$ followed by the well-posed evaluation $\varphi\mapsto c_\varphi(x,\cdot)$, and every spectral function of $T^*T$ is a multiplication operator.

\noindent \emph{Pointwise values.} For $x\in(0,L)$ and $\varphi\in L^2(\R)$, Lemma~\ref{lem:growth}\,(ii) and (iv) show that $Q(x,\cdot)$ and $Q_1(x,\cdot)$ belong to $L^2(\R)$; hence $Q(x,\cdot)\hphi$ and $Q_1(x,\cdot)\hphi$ are integrable and
\begin{equation}\label{eq:pointwise}
c_\varphi(x,t)=\frac{1}{\sqrt{2\pi}}\int_\R Q(x,\eta)\hphi(\eta)e^{i\eta t}\dd\eta,\qquad
\partial_xc_\varphi(x,t)=\frac{1}{\sqrt{2\pi}}\int_\R Q_1(x,\eta)\hphi(\eta)e^{i\eta t}\dd\eta
\end{equation}
are bounded continuous functions of $t$. At the inlet the same holds if $\varphi\in\Hs$ with $s>1/2$ (concentration) or $s>(1+\alpha)/2$ (flux), because $Q(0,\cdot)=1$ and $|Q_1(0,\eta)|\le C_2(1+u)$. At $x=\ell$, $\partial_xc_\varphi$ denotes the derivative from the first layer; the derivative from the second layer equals $\partial_xc_\varphi(\ell^-,t)/n_*$ by \eqref{eq:interface}.

\section{Landweber and Nesterov iterations; algorithms}\label{sec:alg}

\subsection{The iterations and their spectral filters}

\noindent Fix a step size $\omega\in(0,1]$. Since $\nrm{T}=1$ (Corollary~\ref{cor:T}), one has $\omega\nrm{T}^2\le1$, and the function
\begin{equation}\label{eq:lambda}
\lambda(\eta):=\omega\,\sigma(\eta)^2
\end{equation}
takes values in $(0,1]$; in particular $\omega=1$ is admissible, and no estimate of $\nrm{T}$ is needed. The Landweber iteration reads
\begin{equation}\label{eq:LW}
\varphi_0=0,\quad \varphi_{k+1}=\varphi_k+\omega T^*\big(\psi^\delta-T\varphi_k\big),\;\; k\ge0,
\end{equation}
and its Nesterov-accelerated variant with momentum parameter $\beta>1$ reads
\begin{equation}\label{eq:NA}
\varphi_{-1}=\varphi_0=0,\quad \zeta_k=\varphi_k+\frac{k-1}{k+\beta}\big(\varphi_k-\varphi_{k-1}\big),\quad \varphi_{k+1}=\zeta_k+\omega T^*\big(\psi^\delta-T\zeta_k\big),\;\; k\ge0 .
\end{equation}
The frequently used weight $(k-1)/(k+2)$ corresponds to $\beta=2$. Both iterations act diagonally in the frequency domain. Let $r_k$ denote the residual polynomials, defined by $r_k(\lambda)=(1-\lambda)^k$ for \eqref{eq:LW} and by
\begin{equation}\label{eq:rk}
r_{-1}=r_0=1,\quad r_{k+1}(\lambda)=(1-\lambda)\Big[r_k(\lambda)+\frac{k-1}{k+\beta}\big(r_k(\lambda)-r_{k-1}(\lambda)\big)\Big],\;\; k\ge0,
\end{equation}
for \eqref{eq:NA}, and put $q_k(\eta):=1-r_k(\lambda(\eta))$. Then
\begin{equation}\label{eq:spectral}
\hphi_k(\eta)=q_k(\eta)\,P(0,\eta)\,\hpsi^\delta(\eta),\;\; k\ge0 .
\end{equation}
Indeed, write $\hphi_k=p_k(\lambda)\,\omega\,\overline{P(0,\cdot)^{-1}}\,\hpsi^\delta$ and $\widehat{\zeta_k}=p_k^\zeta(\lambda)\,\omega\,\overline{P(0,\cdot)^{-1}}\,\hpsi^\delta$ with polynomials $p_k,p_k^\zeta$. Since $\omega|P(0,\cdot)|^{-2}=\lambda$, \eqref{eq:NA} gives $1-\lambda p_{k+1}=(1-\lambda)(1-\lambda p_k^\zeta)$, and $p_k^\zeta=p_k+\beta_k(p_k-p_{k-1})$ with $\beta_k=(k-1)/(k+\beta)$; hence $\tilde r_k:=1-\lambda p_k$ satisfies \eqref{eq:rk} with $\tilde r_{-1}=\tilde r_0=1$, so that $\tilde r_k=r_k$ (with $\beta_k=0$ for \eqref{eq:LW}), and \eqref{eq:spectral} follows from $\overline{P(0,\cdot)^{-1}}\,\omega/\lambda=P(0,\cdot)$. The reconstructions at the $k$th step are the solutions of the forward problem with inlet $\varphi_k$:
\begin{equation}\label{eq:recon}
c_k(x,\cdot):=\Fo^{-1}\big[q_kP(x,\cdot)\hpsi^\delta\big]=c_{\varphi_k}(x,\cdot),\qquad
\partial_xc_k(x,\cdot):=\Fo^{-1}\big[q_k\,\partial_xP(x,\cdot)\hpsi^\delta\big].
\end{equation}

\noindent For $k\ge1$ we put
\begin{equation}\label{eq:Kq}
K:=k,\ \bar q:=1,\ C_r:=1\;\;\text{(Landweber)},\quad K:=k^2,\  \bar q:=2,\  C_r:=C_{\beta,1/2}\;\;\text{(Nesterov)},
\end{equation}
where $C_{\beta,1/2}$ is the constant of Lemma~\ref{lem:poly}\,(ii) below.

\begin{lemma}\label{lem:poly}
Let $k\in\N_0$ and $\lambda\in[0,1]$. Then the following statements hold.
\begin{enumerate}
\item (Landweber) $0\le r_k(\lambda)\le1$ and $0\le q_k\le\min\{1,k\lambda\}$; moreover, $\lambda^\mu r_k(\lambda)\le(\mu/k)^\mu$ for $\mu>0$ and $k\ge1$.
\item (Nesterov, $\beta>1$) $r_k$ is a real polynomial of degree at most $k$ with $r_k(0)=1$, and $|r_k(\lambda)|\le1$ \cite{Neubauer2017}, \cite[eq.~(14)]{Kindermann2021}. For every $\mu\in[0,(\beta+1)/4)$ there is a constant $C_{\beta,\mu}\ge1$ such that $\lambda^\mu|r_k(\lambda)|\le C_{\beta,\mu}(k+1)^{-2\mu}$ \cite[eq.~(20), proof of Thm.~4]{Kindermann2021}. (There the first bound is stated for $\beta>-1$ and $0\le\lambda<1$, and the second for $\mu\le(\beta+1)/4$ and $\lambda\le1$; they extend to $[0,1]$ by continuity.)
\item (Nesterov, $\beta>1$) $0\le q_k\le2\min\{1,k^2\lambda\}$.
\item (both methods, $k\ge1$) With the notation \eqref{eq:Kq},
\begin{equation}\label{eq:qr}
0\le q_k\le\bar q\min\{1,K\lambda\},\quad |r_k(\lambda)|\le\min\big\{1,\,C_r(K\lambda)^{-1/2}\big\}.
\end{equation}
\end{enumerate}
\end{lemma}

\begin{proof}
(i) Bernoulli's inequality gives $1-(1-\lambda)^k\le k\lambda$, and $\lambda^\mu(1-\lambda)^k$ is maximal at $\lambda=\mu/(k+\mu)$, where it is at most $(\mu/k)^\mu$. (ii) The algebraic properties follow from \eqref{eq:rk} by induction; the bounds are proved in \cite{Kindermann2021} through a representation of $r_k$ by Gegenbauer polynomials.

\noindent (iii) By Markov's inequality \cite{BorweinErdelyi1995}, a real polynomial $p$ of degree at most $k$ satisfies $\max_{[0,1]}|p'|\le2k^2\max_{[0,1]}|p|$. Applied to $r_k$, together with (ii), this yields $|r_k'|\le2k^2$ on $[0,1]$; since $r_k(0)=1$, we obtain $|q_k(\lambda)|=|r_k(0)-r_k(\lambda)|\le2k^2\lambda$. Moreover, $q_k=1-r_k\in[0,2]$ because $|r_k|\le1$.

\noindent (iv) For Landweber, (i) gives the first inequality, and the bound $\lambda^{1/2}r_k\le(2k)^{-1/2}$ gives the second one. For Nesterov, (iii) gives the first inequality, and (ii) with $\mu=1/2$, which is admissible because $\beta>1$, gives $\lambda^{1/2}|r_k|\le C_{\beta,1/2}(k+1)^{-1}\le C_{\beta,1/2}k^{-1}$.
\end{proof}

\noindent For $\beta\in\{1.5,2,3\}$ and $k\le10^4$, a numerical evaluation of \eqref{eq:rk} confirmed $|r_k|\le1$ and $\min r_k>-0.17$. By Lemma~\ref{lem:poly}, both iterations use filters of the following type.

\begin{definition}\label{def:filter}
An \emph{admissible filter} is a function $q=g\circ\lambda$, where $g:[0,1]\to\R$ is bounded and Borel measurable and $|g(\lambda)|\le c_g\lambda$ for some constant $c_g$. For an admissible filter $q$, $x\in[0,L)$ and $\psi^\delta\in L^2(\R)$ we put $\varphi_q:=\Fo^{-1}[qP(0,\cdot)\hpsi^\delta]$ and $c_q(x,\cdot):=\Fo^{-1}[qP(x,\cdot)\hpsi^\delta]$.
\end{definition}

\noindent Since $|qP(x,\cdot)|\le c_g\,\omega\,\sigma|Q(x,\cdot)|\in L^2(\R)$ by Lemma~\ref{lem:growth}, $c_q(x,\cdot)=c_{\varphi_q}(x,\cdot)$ is bounded and continuous, and the same holds for $q\,\partial_xP(x,\cdot)$.

\subsection{The discrepancy principle}

\noindent Let $\tau>1$. Since $\widehat{T\varphi_k}=q_k\hpsi^\delta$, the residual is $\Fo[T\varphi_k-\psi^\delta]=-r_k(\lambda)\hpsi^\delta$, and the discrepancy principle selects
\begin{equation}\label{eq:DP}
k_*=k_*(\delta,\psi^\delta):=\min\big\{k\in\N_0:\ \nrm{r_k(\lambda)\hpsi^\delta}\le\tau\delta\big\}.
\end{equation}

\begin{lemma}\label{lem:kfinite}
Let $\delta>0$, $\tau>1$ and $\psi^\delta\in L^2(\R)$. Then $k_*$ is finite for both iterations. For Landweber iteration the residual norm $\nrm{r_k(\lambda)\hpsi^\delta}$ is nonincreasing in $k$.
\end{lemma}

\begin{proof}
Since $\lambda>0$, \eqref{eq:qr} gives $r_k(\lambda(\eta))\to0$ pointwise, and dominated convergence ($|r_k|\le1$) gives $\nrm{r_k(\lambda)\hpsi^\delta}\to0<\tau\delta$. For Landweber, $r_{k+1}=(1-\lambda)r_k$ with $0\le1-\lambda<1$.
\end{proof}

\noindent For the accelerated iteration, \eqref{eq:DP} is the first crossing of the level $\tau\delta$.

\subsection{Algorithm}

\noindent The record is sampled on a uniform grid of a long time window, the fast Fourier transform \cite{CooleyTukey1965} provides the transforms, and the propagator is evaluated in logarithmic form (Appendix~\ref{app:C}), because $|P(0,\eta)|$ grows like $e^{G_0u}$ and overflows for large frequencies. Algorithm~\ref{alg:main} contains both iterations. For Landweber iteration the closed form \eqref{eq:spectral} and the monotone residual (Lemma~\ref{lem:kfinite}) allow the stopping index to be found by doubling and bisection, with $O(N\log N+N\log k_*)$ operations for $N$ samples, almost independently of $k_*$. The forward--adjoint loop is the form used with a solver in the physical domain, for instance as a building block for variable coefficients: each step costs one forward and one adjoint solve, the iteration count is then decisive, and the reduction of $k_*$ by the accelerated iteration (Theorem~\ref{thm:dp}) matters. The data-free half-widths of Section~\ref{sec:bands} are computed by quadrature as described in Appendix~\ref{app:C}.

\begin{algorithm}[H]
\caption{Landweber iteration and its accelerated variant with discrepancy stopping}\label{alg:main}
\begin{algorithmic}[1]
\Require samples of $\psi^\delta$; $\delta>0$, $\tau>1$, $\omega\in(0,1]$; method (Landweber, or Nesterov with $\beta>1$); depths $x_1,\dots,x_m$
\Ensure $k_*$, $\varphi_{k_*}$, and $c_{k_*}(x_i,\cdot)$, $\partial_xc_{k_*}(x_i,\cdot)$
\State $\hpsi\gets\mathrm{FFT}(\psi^\delta)$; compute $a\gets\log|P(0,\eta)|$ and $\log\lambda\gets\log\omega-2a$ on the frequency grid
\If{Landweber, spectral option}
\State $\mathfrak r(k):=\nrm{\exp(k\,\mathrm{log1p}(-\lambda))\,\hpsi}$ \Comment{residual norm of $\varphi_k$, $O(N)$}
\State $k_*\gets0$ if $\mathfrak r(0)\le\tau\delta$; otherwise double $k$ until $\mathfrak r(k)\le\tau\delta$ and bisect, using that $\mathfrak r$ is nonincreasing
\State $\hphi_{k_*}\gets q_{k_*}P(0,\cdot)\hpsi$ \Comment{closed form \eqref{eq:spectral}}
\Else \Comment{forward--adjoint loop}
\State $\varphi_{-1},\varphi_0,g_{-1},g_0\gets0$, $k\gets0$ \Comment{$g_k$ stores $T\varphi_k$}
\While{$\nrm{g_k-\psi^\delta}>\tau\delta$}
\State $\beta_k\gets(k-1)/(k+\beta)$ (Nesterov) or $\beta_k\gets0$ (Landweber)
\State $\zeta\gets\varphi_k+\beta_k(\varphi_k-\varphi_{k-1})$; $\ h\gets g_k+\beta_k(g_k-g_{k-1})$ \Comment{$h=T\zeta$}
\State $d\gets\omega\,T^*(\psi^\delta-h)$; $\ \varphi_{k+1}\gets\zeta+d$; $\ g_{k+1}\gets h+Td$; $\ k\gets k+1$ \Comment{one adjoint, one forward solve}
\EndWhile
\State $k_*\gets k$; $\ \hphi_{k_*}\gets\mathrm{FFT}(\varphi_{k_*})$
\EndIf
\State $c_{k_*}(x_i,\cdot)\gets\mathrm{IFFT}\big(Q(x_i,\cdot)\hphi_{k_*}\big)$, $\ \partial_xc_{k_*}(x_i,\cdot)\gets\mathrm{IFFT}\big(Q_1(x_i,\cdot)\hphi_{k_*}\big)$, $i=1,\dots,m$
\end{algorithmic}
\end{algorithm}

\begin{remark}[Preconditioning in a Hilbert scale]\label{rem:precond}
Replacing $\omega T^*$ by $\omega_r\Lambda^{2r}T^*$, where $\Lambda^{2r}$ multiplies by $(1+\eta^2)^r$ and $\omega_r:=1/\sup_\eta(1+\eta^2)^r\sigma^2<\infty$, gives Landweber iteration in $H^{-r}(\R)$ \cite{Neubauer2000,EggerNeubauer2005}; Lemma~\ref{lem:kbound} with $s+r$ in place of $s$ and $\lambda_r:=\omega_r(1+\eta^2)^r\sigma^2$ in place of $\lambda$ bounds its stopping index by $C\omega_r^{-1}(\varrho/\delta)^2\Lg^{-4(s+r)/\alpha}$. The gain $\Lg^{-4r/\alpha}$ is only a power of $\Lg$ and leaves the exponential order $e^{2G_0u_\delta}$ of the bound unchanged (Remark~\ref{rem:counts}), whereas for finitely smoothing operators the gain is a power of $\delta$ \cite{EggerNeubauer2005}; nevertheless, since $4r/\alpha$ is large for small $\alpha$, the gain can be numerically large (Section~\ref{sec:num}). The bands of Theorem~\ref{thm:band} hold for this iteration with the same proof, since its filter is a real even function of $\eta$ bounded by a multiple of $\lambda_r$; their half-width at $k_*$, however, can deteriorate for large $r$ (Section~\ref{sec:num}).
\end{remark}

\section{Certified bands at every iteration}\label{sec:bands}

\noindent The a priori information is a Sobolev bound on the inlet history. For $s\ge0$, $\varrho>0$ and $\delta>0$ we put $\ws(\eta):=(1+\eta^2)^{-s/2}$ and define the admissible class
\begin{equation}\label{eq:class}
\W(\varrho,\delta):=\big\{(\varphi,\psi^\delta):\ \varphi\in\Hs \text{ real},\ \nrm{\varphi}_{\Hs}\le\varrho,\ \psi^\delta\in L^2(\R),\ \nrm{T\varphi-\psi^\delta}\le\delta\big\}.
\end{equation}
Throughout this section and the next one we assume the following standing hypothesis:
\begin{equation*}\tag{S}\label{eq:S}
s\ge0,\;\; x\in[0,L);\;\;\text{if } x=0:\ s>1/2 \text{ (concentration)},\ s>(1+\alpha)/2 \text{ (flux)}.
\end{equation*}
Under (S) the pointwise values \eqref{eq:pointwise} are defined for every $\varphi\in\Hs$. For an admissible filter $q$ (Definition~\ref{def:filter}) we define the half-widths
\begin{align}
\Delta_q(x)&:=\frac{1}{\sqrt{2\pi}}\Big[\delta\,\nrm{q\,P(x,\cdot)}+\varrho\,\nrm{(1-q)\,Q(x,\cdot)\,\ws}\Big],\label{eq:Delta}\\
\Delta_q^{(1)}(x)&:=\frac{1}{\sqrt{2\pi}}\Big[\delta\,\nrm{q\,\partial_xP(x,\cdot)}+\varrho\,\nrm{(1-q)\,Q_1(x,\cdot)\,\ws}\Big],\label{eq:Delta1}
\end{align}
and we write $\Delta_k(x)$, $\Delta^{(1)}_k(x)$ for $q=q_k$; all norms are finite under (S). For the residual-based band we introduce, for $a,b>0$,
\begin{equation}\label{eq:Bx}
\begin{gathered}
B_x(a,b):=\frac{1}{\sqrt{2\pi}}\inf_{U\ge0}\Big[a\,I_x(U)^{1/2}+b\,J_x(U)^{1/2}\Big],\\
I_x(U):=\int_{u(\eta)\le U}|P(x,\eta)|^2\dd\eta,\qquad J_x(U):=\int_{u(\eta)>U}|Q(x,\eta)|^2\ws(\eta)^2\dd\eta,
\end{gathered}
\end{equation}
and $B_x^{(1)}(a,b)$ is defined in the same way with $\partial_xP$ and $Q_1$ in place of $P$ and $Q$. Note that $|P(x,\cdot)|=|Q(x,\cdot)|/\sigma$.

\begin{theorem}\label{thm:band}
Assume (S), let $\varrho,\delta>0$ and let $q$ be an admissible filter; in particular, $q$ may be the filter $q_k$ of Landweber iteration or of its accelerated variant at any step $k\in\N_0$. Then the following statements hold.
\begin{enumerate}
\item For every $(\varphi,\psi^\delta)\in\W(\varrho,\delta)$ and every $t\in\R$, $|c_q(x,t)-c_\varphi(x,t)|\le\Delta_q(x)$.
\item (Exactness) For every $t\in\R$, $\sup_{(\varphi,\psi^\delta)\in\W(\varrho,\delta)}|c_q(x,t)-c_\varphi(x,t)|=\Delta_q(x)$; the supremum is attained and does not depend on $t$.
\item (Data-driven stopping) Let $\{q_k\}_{k\ge0}$ be the filters of either iteration and $\hat k:L^2(\R)\to\N_0$ an arbitrary map, for example $\hat k(\psi^\delta)=k_*(\delta,\psi^\delta)$ from \eqref{eq:DP}. Then $|c_{\hat k(\psi^\delta)}(x,t)-c_\varphi(x,t)|\le\Delta_{\hat k(\psi^\delta)}(x)$ for every $(\varphi,\psi^\delta)\in\W(\varrho,\delta)$ and $t\in\R$.
\item (Residual band) If $\tau\ge0$, $(\varphi,\psi^\delta)\in\W(\varrho,\delta)$ and $\nrm{T\varphi_q-\psi^\delta}\le\tau\delta$, then $\varphi_q\in\Hs$ and $|c_q(x,t)-c_\varphi(x,t)|\le B_x\big((\tau+1)\delta,\ \varrho+\nrm{\varphi_q}_{\Hs}\big)$ for every $t\in\R$.
\end{enumerate}
The same statements hold for the flux, with $\partial_xc_q$, $\partial_xc_\varphi$, $\Delta^{(1)}_q$ and $B^{(1)}_x$.
\end{theorem}

\begin{proof}
We give the proof for the concentration; for the flux, $P(x,\cdot)$ and $Q(x,\cdot)$ are replaced by $\partial_xP(x,\cdot)$ and $Q_1(x,\cdot)$, and the argument is the same.

\noindent (i) Let $(\varphi,\psi^\delta)\in\W(\varrho,\delta)$ and put $\he:=\hpsi^\delta-\hphi/P(0,\cdot)$, so that $\nrm{\he}=\nrm{\psi^\delta-T\varphi}\le\delta$. Since $qP(x,\cdot)\hpsi^\delta=q\,Q(x,\cdot)\hphi+qP(x,\cdot)\he$, we obtain
\begin{equation}\label{eq:errrep}
c_q(x,t)-c_\varphi(x,t)=\frac{1}{\sqrt{2\pi}}\int_\R\Big[q(\eta)P(x,\eta)\he(\eta)-\big(1-q(\eta)\big)Q(x,\eta)\hphi(\eta)\Big]e^{i\eta t}\dd\eta,
\end{equation}
where both parts are integrable. The Cauchy--Schwarz inequality gives $\big|\int qP(x,\cdot){\he}\,e^{i\eta t}\dd\eta\big|\le\nrm{qP(x,\cdot)}\,\delta$. Writing $(1-q)Q\hphi=\big[(1-q)Q\ws\big]\big[\ws^{-1}\hphi\big]$ and using $\nrm{\ws^{-1}\hphi}=\nrm{\varphi}_{\Hs}\le\varrho$, we obtain $\big|\int(1-q)Q{\hphi}\,e^{i\eta t}\dd\eta\big|\le\nrm{(1-q)Q(x,\cdot)\ws}\,\varrho$. Adding the two estimates yields (i).

\noindent (ii) Fix $t$ and put $S:=\nrm{qP(x,\cdot)}$ and $A:=\nrm{(1-q)Q(x,\cdot)\ws}$. Define
\[
\he^\sharp(\eta):=\frac{\delta}{S}\,\overline{q(\eta)P(x,\eta)}\,e^{-i\eta t},\qquad
\hphi^\sharp(\eta):=-\frac{\varrho}{A}\,\overline{\big(1-q(\eta)\big)Q(x,\eta)}\,\ws(\eta)^2\,e^{-i\eta t},
\]
with the convention that $\he^\sharp=0$ if $S=0$ and $\hphi^\sharp=0$ if $A=0$. Since $q$ is real and even and $P(x,-\eta)=\overline{P(x,\eta)}$, both functions are Hermitian; hence $e^\sharp:=\Fo^{-1}\he^\sharp$ and $\varphi^\sharp:=\Fo^{-1}\hphi^\sharp$ are real. Moreover $\nrm{e^\sharp}=\delta$ and $\nrm{\varphi^\sharp}_{\Hs}^2=\varrho^2A^{-2}\int|(1-q)Q|^2\ws^4\ws^{-2}\dd\eta=\varrho^2$. Therefore the pair $(\varphi^\sharp,\psi^{\delta,\sharp})$ with $\psi^{\delta,\sharp}:=T\varphi^\sharp+e^\sharp$ belongs to $\W(\varrho,\delta)$, since $T$ maps real functions to real functions. Inserting this pair into \eqref{eq:errrep}, we obtain
\[
c_q(x,t)-c_{\varphi^\sharp}(x,t)=\frac{1}{\sqrt{2\pi}}\Big[\frac{\delta}{S}\int_\R|qP(x,\cdot)|^2\dd\eta+\frac{\varrho}{A}\int_\R|(1-q)Q(x,\cdot)\ws|^2\dd\eta\Big]=\Delta_q(x).
\]
Together with (i), this proves that the supremum equals $\Delta_q(x)$ and is attained. The value $\Delta_q(x)$ is independent of $t$, and hence so is the supremum.

\noindent (iii) For a fixed pair $(\varphi,\psi^\delta)$ the number $k:=\hat k(\psi^\delta)$ is a fixed integer; hence (i) with $q=q_k$ applies.

\noindent (iv) One has $|qP(0,\cdot)|(1+\eta^2)^{s/2}\le c_g\,\omega\,\sigma(1+\eta^2)^{s/2}$, which is bounded by Lemma~\ref{lem:growth}\,(i); consequently $\varphi_q\in\Hs$. Put $e:=\varphi_q-\varphi$. Then $\nrm{Te}\le\nrm{T\varphi_q-\psi^\delta}+\nrm{\psi^\delta-T\varphi}\le(\tau+1)\delta$ and $\nrm{e}_{\Hs}\le\nrm{\varphi_q}_{\Hs}+\varrho$. Moreover, $c_q(x,\cdot)-c_\varphi(x,\cdot)=c_e(x,\cdot)$. For every $U\ge0$, the Cauchy--Schwarz inequality on $\{u\le U\}$ and on $\{u>U\}$ gives
\[
\sqrt{2\pi}\,|c_e(x,t)|\le\int_{u\le U}\frac{|Q|}{\sigma}\,\sigma|\he|\dd\eta+\int_{u>U}|Q|\ws\,\ws^{-1}|\he|\dd\eta\le I_x(U)^{1/2}\nrm{Te}+J_x(U)^{1/2}\nrm{e}_{\Hs},
\]
because $\nrm{\sigma\he}=\nrm{Te}$. Taking the infimum over $U$ yields the assertion, since $B_x$ is nondecreasing in both arguments.
\end{proof}

\begin{remark}[Semi-convergence curve]\label{rem:semiconv}
For Landweber iteration the stability part $\delta\nrm{q_kP(x,\cdot)}$ of $\Delta_k(x)$ is nondecreasing and the approximation part $\varrho\nrm{r_kQ(x,\cdot)\ws}$ nonincreasing in $k$; moreover $\Delta_k(x)\to\infty$, by monotone convergence, since $q_k\to1$ and $\int_\R|P(x,\eta)|^2\dd\eta=\infty$ (Lemma~\ref{lem:energy}\,(ii)). Hence $k\mapsto\Delta_k(x)$ is a data-free semi-convergence curve with a minimiser $k_{\rm opt}(x)$, computable as in Appendix~\ref{app:C}; for the accelerated iteration it is computed in the same way.
\end{remark}

\begin{remark}[Use of the bands]\label{rem:useband}
By (iii), the iteration can be monitored and stopped by any rule without losing the certificate. Since the band of (i) and the residual band of (iv) are both certified, so is their intersection; at the discrepancy index its half-width is $\min\{\Delta_{k_*}(x),B_x((\tau+1)\delta,\varrho+\nrm{\varphi_{k_*}}_{\Hs})\}$, and at any other index one may use (iv) with $\tau\delta$ replaced by the computed residual. The bands require $\varrho$ and $s$, whereas the discrepancy principle does not; without a bound on the inlet no finite band exists, since the lower bound of Theorem~\ref{thm:lower} tends to infinity as $\varrho\to\infty$. Every admissible $\varrho$ is at least the computable quantity $\varrho_{\min}(\psi^\delta):=\min\{\nrm{\varphi}_{\Hs}:\nrm{T\varphi-\psi^\delta}\le\delta\}$.
\end{remark}

\section{Convergence rates and stopping}\label{sec:rates}

\noindent We put $\Lg:=\ln(\varrho/\delta)$ and introduce the exponents and rate functions
\begin{equation}\label{eq:kappa}
\varsigma_0(x):=\frac1\alpha-\frac12-\frac{2s\,(1-\theta(x))}{\alpha},\quad \varsigma_1(x):=\varsigma_0(x)+1,\quad \epsilon_0:=\frac{2s-1}{\alpha},\quad \epsilon_1:=\frac{2s-1-\alpha}{\alpha},
\end{equation}
\begin{equation}\label{eq:rate}
\mathcal R(x):=\begin{cases}\varrho^{1-\theta(x)}\delta^{\theta(x)}\,\Lg^{\varsigma_0(x)}, & 0<x<L,\\ \varrho\,\Lg^{-\epsilon_0}, & x=0,\end{cases}\;\;
\mathcal R^{(1)}(x):=\begin{cases}\varrho^{1-\theta(x)}\delta^{\theta(x)}\,\Lg^{\varsigma_1(x)}, & 0<x<L,\\ \varrho\,\Lg^{-\epsilon_1}, & x=0.\end{cases}
\end{equation}
Constants $C$, $c$ and thresholds $\Lg_0$ depend only on the model parameters, $s$, $\omega$, $\beta$ and, where indicated, on $x$ and $\tau$, but not on $\delta$, $\varrho$, $t$ or the data. For $X\ge e^{G_0}$ we denote by $\mathfrak u(X)\ge1$ the unique root of
\begin{equation}\label{eq:udelta}
e^{G_0U}\,U^{2s/\alpha}=X ,
\end{equation}
which exists because the left-hand side increases from $e^{G_0}$ to $\infty$ on $[1,\infty)$. Since $\ln U\ge0$, one has $\mathfrak u(X)\le G_0^{-1}\ln X$; moreover, there is $X_1\ge e^{G_0}$ such that $\mathfrak u(X)\ge(2G_0)^{-1}\ln X$ for $X\ge X_1$, because $(2s/\alpha)\ln U\le G_0U$ for all large $U$. The number $u_\delta:=\mathfrak u(\varrho/\delta)$ is the effective cut-off in the variable $u=|\eta|^{\alpha/2}$: at $u=u_\delta$ the amplified noise $\delta e^{G_0u}$ balances the size $\varrho u^{-2s/\alpha}$ of the a priori bound in the frequency domain.

\subsection{A pointwise conditional stability estimate}

\begin{lemma}\label{lem:Bx}
Assume (S). Then there are constants $X_0\ge e$ and $C$, depending on $x$, such that for all $a,b>0$ with $b/a\ge X_0$ the following estimates hold.
\begin{enumerate}
\item If $0<x<L$, then
\[
B_x(a,b)\le C\,a^{\theta(x)}b^{1-\theta(x)}\big(\ln(b/a)\big)^{\varsigma_0(x)}\quad\text{and}\quad B^{(1)}_x(a,b)\le C\,a^{\theta(x)}b^{1-\theta(x)}\big(\ln(b/a)\big)^{\varsigma_1(x)}.
\]
\item If $x=0$, then $B_0(a,b)\le C\,b\,\big(\ln(b/a)\big)^{-\epsilon_0}$ and $B^{(1)}_0(a,b)\le C\,b\,\big(\ln(b/a)\big)^{-\epsilon_1}$.
\end{enumerate}
\end{lemma}

\noindent The proof is given in Appendix~\ref{app:B}. The factor $(\ln(b/a))^{1/\alpha-1/2}$ in $\varsigma_0$ is the Jacobian of $\eta=u^{2/\alpha}$ near the cut-off, since a pointwise error is an $L^1$ quantity in $\eta$.

\subsection{The discrepancy principle}

\begin{theorem}\label{thm:dp}
Assume (S), let $\tau>1$, and consider Landweber iteration with $\omega\in(0,1]$ or the accelerated iteration with $\omega\in(0,1]$ and $\beta>1$, stopped at $k_*=k_*(\delta,\psi^\delta)$ from \eqref{eq:DP}. Then there are $\Lg_0$ and $C_\tau$, depending on $\tau$, such that for $\Lg\ge\Lg_0$ and every $(\varphi,\psi^\delta)\in\W(\varrho,\delta)$ the following statements hold.
\begin{enumerate}
\item (Stopping index) $k_*\le C_\tau(\varrho/\delta)^2\Lg^{-4s/\alpha}$ for Landweber iteration, and $k_*\le C_\tau(\varrho/\delta)\Lg^{-2s/\alpha}$ for the accelerated iteration.
\item (Smoothness of the iterate) $\nrm{\varphi_{k_*}}_{\Hs}\le C_\tau\varrho$.
\item (Rates) With constants depending also on $x$, $\sup_{t}|c_{k_*}(x,t)-c_\varphi(x,t)|\le C_\tau\mathcal R(x)$ and $\sup_{t}|\partial_xc_{k_*}(x,t)-\partial_xc_\varphi(x,t)|\le C_\tau\mathcal R^{(1)}(x)$.
\item (Residual band) $B_x\big((\tau+1)\delta,\varrho+\nrm{\varphi_{k_*}}_{\Hs}\big)\le C_\tau\mathcal R(x)$ and $B^{(1)}_x\big((\tau+1)\delta,\varrho+\nrm{\varphi_{k_*}}_{\Hs}\big)\le C_\tau\mathcal R^{(1)}(x)$.
\end{enumerate}
\end{theorem}

\begin{proof}
We write $p:=2s/\alpha$, and $K_*:=k_*$ for Landweber iteration and $K_*:=k_*^2$ for the accelerated iteration. Let $(\varphi,\psi^\delta)\in\W(\varrho,\delta)$ and $\he:=\hpsi^\delta-\hphi/P(0,\cdot)$, so that $\nrm{\he}\le\delta$.

\noindent (i) If $k_*\le3$, the assertion holds as soon as the right-hand side is at least $3$, which is the case for $\Lg\ge\Lg_0$. If $k_*\ge4$, Lemma~\ref{lem:kbound} bounds $k:=k_*-1$ by $CX^2(\ln X)^{-2p}$ (Landweber) or $CX(\ln X)^{-p}$ (Nesterov), with $X=c_*\varrho/((\tau-1)\delta)$. Since $\ln X=\Lg+\ln(c_*/(\tau-1))\ge\Lg/2$ for $\Lg\ge\Lg_0$, and $k_*\le2k$, assertion (i) follows.

\noindent (ii) If $k_*=0$, then $\varphi_{k_*}=0$. Otherwise \eqref{eq:spectral} gives $\hphi_{k_*}=q_{k_*}\hphi+q_{k_*}P(0,\cdot)\he$. The first term satisfies $\nrm{\ws^{-1}q_{k_*}\hphi}\le\bar q\varrho$ by \eqref{eq:qr}. For the second, Lemma~\ref{lem:noiseHs} gives $\nrm{\ws^{-1}q_{k_*}P(0,\cdot)\he}\le C\delta K_*^{1/2}(1+\ln K_*)^{p}$. By (i), $K_*\le C(\varrho/\delta)^2\Lg^{-2p}$; hence $1+\ln K_*\le C\Lg$, and since $K\mapsto K^{1/2}(1+\ln K)^p$ is nondecreasing, we obtain $\delta K_*^{1/2}(1+\ln K_*)^p\le C\delta(\varrho/\delta)\Lg^{-p}\Lg^{p}=C\varrho$. Adding the two parts proves (ii).

\noindent (iii) and (iv). Put $e:=\varphi_{k_*}-\varphi$. Then $\nrm{Te}\le\nrm{T\varphi_{k_*}-\psi^\delta}+\nrm{\psi^\delta-T\varphi}\le(\tau+1)\delta$, and (ii) gives $\nrm{e}_{\Hs}\le(1+C_\tau)\varrho$. Theorem~\ref{thm:band}\,(iv), applied with $q=q_{k_*}$, yields
\[
|c_{k_*}(x,t)-c_\varphi(x,t)|\le B_x\big((\tau+1)\delta,\varrho+\nrm{\varphi_{k_*}}_{\Hs}\big)\le B_x\big((\tau+1)\delta,(1+C_\tau)\varrho\big),
\]
because $B_x$ is nondecreasing. We apply Lemma~\ref{lem:Bx} with $a=(\tau+1)\delta$ and $b=(1+C_\tau)\varrho$. Then $\ln(b/a)=\Lg+\ln\big((1+C_\tau)/(\tau+1)\big)$ lies between $\Lg/2$ and $2\Lg$ for $\Lg\ge\Lg_0$, and $a^{\theta}b^{1-\theta}\le C\varrho^{1-\theta}\delta^\theta$; therefore $B_x\le C\mathcal R(x)$, whatever the sign of $\varsigma_0(x)$. The flux is treated in the same way with $B^{(1)}_x$.
\end{proof}

\begin{remark}[On the hypotheses]\label{rem:dphyp}
(i) The condition $\tau>1$ is used in the first step of the proof, and the constants grow at most like $(\tau-1)^{-2}$ (Landweber) and $(\tau-1)^{-1}$ (Nesterov) in Theorem~\ref{thm:dp}\,(i) as $\tau\downarrow1$. (ii) For the accelerated iteration, Step~2 of the proof of Lemma~\ref{lem:kbound} uses Lemma~\ref{lem:poly}\,(ii) with an exponent $\mu>1/2$; this requires $(\beta+1)/4>1/2$, that is, $\beta>1$. For $\beta\le1$ we make no claim. (iii) Theorem~\ref{thm:dp}\,(i) is an upper bound only. A matching lower bound does not hold in general: for $\psi^\delta=0$ one has $k_*=0$. (iv) The certified band $c_{k_*}\pm\Delta_{k_*}(x)$ of Theorem~\ref{thm:band}\,(iii) remains valid, but its half-width need not decay at the rate $\mathcal R(x)$: for $\psi^\delta=0$ it equals $\Delta_0(x)=(2\pi)^{-1/2}\varrho\nrm{Q(x,\cdot)\ws}$, independently of $\delta$. The residual band of Theorem~\ref{thm:dp}\,(iv) decays at the rate $\mathcal R(x)$ for every admissible pair; this is why the intersection of the two bands (Remark~\ref{rem:useband}) is recommended in practice. Statements (i) and (ii) of Theorem~\ref{thm:dp} do not involve $x$.
\end{remark}

\begin{remark}[Iteration counts]\label{rem:counts}
Since $u_\delta\le G_0^{-1}\Lg$ and $u_\delta\ge(2G_0)^{-1}\Lg$ for $\Lg\ge\Lg_0$, the identity $(\varrho/\delta)\Lg^{-2s/\alpha}=e^{G_0u_\delta}(u_\delta/\Lg)^{2s/\alpha}$ shows that the bounds in Theorem~\ref{thm:dp}\,(i), as well as the a priori index $k(\delta)$ of Corollary~\ref{cor:optimal}, are of order $e^{2G_0u_\delta}$ for Landweber iteration and of order $e^{G_0u_\delta}$ for the accelerated iteration. By Lemma~\ref{lem:growth}\,(i), $e^{G_0u_\delta}$ is, up to constants, the amplification $1/\sigma$ at the effective cut-off frequency $|\eta|=u_\delta^{2/\alpha}$. Thus the bound for Landweber iteration is about the square of this amplification, while the bound for the accelerated iteration is about the amplification itself. These bounds hold uniformly over the admissible class; for a particular record the index $k_*$ may be much smaller, for instance $k_*=0$ when $\nrm{\psi^\delta}\le\tau\delta$.
\end{remark}

\subsection{Lower bound and order optimality}

\noindent For fixed $x$, $t$, $\delta$ and $\varrho$, a reconstruction method is an arbitrary map $\mathcal M:L^2(\R)\to\R$ that assigns an estimate of $c_\varphi(x,t)$ (or of $\partial_xc_\varphi(x,t)$) to each record; the map may be nonlinear and discontinuous. Its worst-case error is
\[
e_{x,t}(\mathcal M):=\sup_{(\varphi,\psi^\delta)\in\W(\varrho,\delta)}\big|\mathcal M(\psi^\delta)-c_\varphi(x,t)\big|,
\]
and $e^{(1)}_{x,t}(\mathcal M)$ is defined in the same way for the flux; as usual \cite{Vainikko1987,MelkmanMicchelli1979}, lower bounds come from pairs of admissible inlets that share the same record.

\begin{theorem}\label{thm:lower}
Assume (S) and let $t\in\R$. Then there are $\Lg_0$ and $c>0$, depending on $x$, such that for $\Lg\ge\Lg_0$ and every map $\mathcal M:L^2(\R)\to\R$,
\[
e_{x,t}(\mathcal M)\ge c\,\mathcal R(x),\qquad e^{(1)}_{x,t}(\mathcal M)\ge c\,\mathcal R^{(1)}(x).
\]
\end{theorem}

\noindent The proof is given in Appendix~\ref{app:B}. It uses test inlets whose spectra are concentrated on the frequency band $u_\delta\le|\eta|^{\alpha/2}\le u_\delta+1$ when $x>0$, and on the tail $|\eta|^{\alpha/2}\ge G_0^{-1}\ln(\Cs\varrho/\delta)$ when $x=0$; besides the upper bounds of Lemma~\ref{lem:growth}, only its lower bounds (iii) and (v) are used.

\begin{corollary}\label{cor:optimal}
Assume (S), let $\tau>1$, and consider Landweber iteration with $\omega\in(0,1]$ or the accelerated iteration with $\beta>1$. Let $k(\delta):=\lceil(\varrho/\delta)^2\Lg^{-4s/\alpha}\rceil$ for Landweber iteration and $k(\delta):=\lceil(\varrho/\delta)\Lg^{-2s/\alpha}\rceil$ for the accelerated iteration. Then there are $\Lg_0$, $c$ and $C$, depending on $x$, such that for $\Lg\ge\Lg_0$ and every $t\in\R$ the following statements hold.
\begin{enumerate}
\item (A priori index) $\Delta_{k(\delta)}(x)\le C\,\mathcal R(x)$ and $\Delta^{(1)}_{k(\delta)}(x)\le C\,\mathcal R^{(1)}(x)$; hence, by Theorem~\ref{thm:band}\,(i), $\sup_t|c_{k(\delta)}(x,t)-c_\varphi(x,t)|\le C\mathcal R(x)$ and $\sup_t|\partial_xc_{k(\delta)}(x,t)-\partial_xc_\varphi(x,t)|\le C\mathcal R^{(1)}(x)$ for every $(\varphi,\psi^\delta)\in\W(\varrho,\delta)$. The index $k(\delta)$ does not depend on $x$.
\item (Order optimality) With $\mathcal M_*(\psi^\delta):=c_{k_*(\delta,\psi^\delta)}(x,t)$, the method defined by the discrepancy principle,
\begin{gather*}
c\,\mathcal R(x)\le\inf_{\mathcal M}e_{x,t}(\mathcal M)\le\inf_{k\ge0}\Delta_k(x)\le\Delta_{k(\delta)}(x)\le C\,\mathcal R(x),\\
c\,\mathcal R(x)\le e_{x,t}(\mathcal M_*)\le C_\tau\,\mathcal R(x),
\end{gather*}
and the analogous chains hold for the flux with $\mathcal R^{(1)}$.
\end{enumerate}
In particular, both iterations stopped by the discrepancy principle are order-optimal for pointwise recovery of concentration and flux at every depth $x\in[0,L)$, uniformly in $t$, and $\Delta_{k(\delta)}(x)\le(C/c)\inf_k\Delta_k(x)$ at every depth.
\end{corollary}

\begin{proof}
Assertion (i) is proved in Appendix~\ref{app:B}: by Lemma~\ref{lem:poly}\,(iv) the filter acts as a smooth cut-off at $u\approx(2G_0)^{-1}\ln K$, and $k(\delta)$ places this cut-off at $u_\delta$; the balance $K^{1/2}=(\varrho/\delta)\Lg^{-2s/\alpha}$ does not depend on $x$. In (ii), the second inequality of the first chain holds because, by Theorem~\ref{thm:band}\,(ii), $\Delta_k(x)$ is the worst-case error of the linear method $\psi^\delta\mapsto c_k(x,t)$; the remaining inequalities are Theorem~\ref{thm:lower}, assertion (i) and Theorem~\ref{thm:dp}\,(iii).
\end{proof}

\noindent Corollary~\ref{cor:optimal} is a statement about orders; no claim of optimality of the constants is made. In particular, $(\varrho/\delta)^2\Lg^{-4s/\alpha}$ can be smaller than $1$ for moderate $\delta$, so that $k(\delta)=1$ (Section~\ref{sec:num}); the constant omitted in $k(\delta)$ then matters, whereas the discrepancy principle needs no such constant.

\subsection{Gevrey-type smoothness: absence of saturation}

\noindent Stronger a priori information is often formulated through Gevrey-type conditions, as in \cite{Quan2021}. In the present setting such conditions take the form of a source condition $\varphi=(T^*T)^\mu w$, that is, $\nrm{\sigma^{-2\mu}\hphi}\le\varrho$ with $\mu>0$. By Lemma~\ref{lem:growth}\,(i),
\[
\Cs^{-2\mu}\nrm{e^{2\mu G_0|\cdot|^{\alpha/2}}\hphi}\le\nrm{\sigma^{-2\mu}\hphi}\le\Cw^{2\mu}\nrm{e^{2\mu G_0|\cdot|^{\alpha/2}}\hphi},
\]
so that the condition describes a Gevrey class in time. We put $\W_\mu(\varrho,\delta):=\{(\varphi,\psi^\delta):\varphi\in L^2(\R)\text{ real},\ \nrm{\sigma^{-2\mu}\hphi}\le\varrho,\ \psi^\delta\in L^2(\R)\text{ real},\ \nrm{T\varphi-\psi^\delta}\le\delta\}$; pointwise values are defined for every $x\in[0,L)$, because $\hphi$ is integrable.

\begin{proposition}\label{prop:gevrey}
Let $\mu>0$, $\tau>1$, $\omega\in(0,1]$ and $x\in[0,L)$. Then the following statements hold.
\begin{enumerate}
\item For Landweber iteration stopped by the discrepancy principle there are $\Lg_0$ and $C$, depending on $\mu$, $\tau$ and $x$, such that for $\Lg\ge\Lg_0$ and every $(\varphi,\psi^\delta)\in\W_\mu(\varrho,\delta)$,
\[
\sup_{t\in\R}|c_{k_*}(x,t)-c_\varphi(x,t)|\le C\,\varrho^{\frac{1-\theta(x)}{2\mu+1}}\,\delta^{\frac{2\mu+\theta(x)}{2\mu+1}}\,\Lg^{\frac1\alpha-\frac12}.
\]
\item For the accelerated iteration with $\beta>1$, the same estimate holds whenever $0<\mu<(\beta-1)/4$.
\item For every map $\mathcal M:L^2(\R)\to\R$ and every $t\in\R$, $\sup_{(\varphi,\psi^\delta)\in\W_\mu(\varrho,\delta)}|\mathcal M(\psi^\delta)-c_\varphi(x,t)|\ge c\,\varrho^{\frac{1-\theta(x)}{2\mu+1}}\delta^{\frac{2\mu+\theta(x)}{2\mu+1}}\Lg^{\frac1\alpha-\frac12}$ for $\Lg\ge\Lg_0$, where $c>0$ depends on $\mu$ and $x$.
\end{enumerate}
\end{proposition}

\begin{proof}
Let $(\varphi,\psi^\delta)\in\W_\mu(\varrho,\delta)$, $\he:=\hpsi^\delta-\hphi/P(0,\cdot)$, and let $K_*$ be as in the proof of Theorem~\ref{thm:dp}.

\noindent \emph{Stopping index.} If $k_*\le1$, the bound below is trivial for $\Lg\ge\Lg_0$; otherwise let $k:=k_*-1\ge1$. As in Step~3 of the proof of Lemma~\ref{lem:kbound}, $(\tau-1)\delta<\nrm{r_k(\lambda)\sigma\hphi}\le\varrho\sup_\eta|r_k(\lambda)|\sigma^{1+2\mu}=\varrho\,\omega^{-\mu-1/2}\sup_{\lambda}|r_k(\lambda)|\lambda^{\mu+1/2}$. For Landweber iteration Lemma~\ref{lem:poly}\,(i) bounds the last supremum by $((\mu+1/2)/k)^{\mu+1/2}$; for the accelerated iteration Lemma~\ref{lem:poly}\,(ii) with the exponent $\mu+1/2<(\beta+1)/4$ bounds it by $C(k+1)^{-2\mu-1}$. In both cases it follows that $K_*\le C(\varrho/\delta)^{2/(2\mu+1)}$ for $\Lg\ge\Lg_0$.

\noindent \emph{Error splitting.} By \eqref{eq:errrep} with $q=q_{k_*}$, the error equals $\mathcal N-\mathcal A$, with the noise term $\mathcal N:=(2\pi)^{-1/2}\int q_{k_*}P(x,\cdot){\he}\,e^{i\eta t}\dd\eta$ and the approximation term $\mathcal A:=(2\pi)^{-1/2}\int r_{k_*}Q(x,\cdot){\hphi}\,e^{i\eta t}\dd\eta$. Lemma~\ref{lem:SA}\,(i) bounds the noise term by $C\delta K_*^{(1-\theta)/2}(1+\ln K_*)^{1/\alpha-1/2}$, which is nondecreasing in $K_*$; hence it is at most
\[
C\delta(\varrho/\delta)^{(1-\theta)/(2\mu+1)}\Lg^{1/\alpha-1/2}=C\varrho^{\frac{1-\theta}{2\mu+1}}\delta^{\frac{2\mu+\theta}{2\mu+1}}\Lg^{1/\alpha-1/2}.
\] To bound $\mathcal A$, fix $U\ge1$ and split the integral at $u=U$:
\[
\int_\R|r_{k_*}Q\hphi|\dd\eta\le I_x(U)^{1/2}\,\nrm{r_{k_*}\sigma\hphi}+\Big(\int_{u>U}|Q|^2\sigma^{4\mu}\dd\eta\Big)^{1/2}\nrm{\sigma^{-2\mu}\hphi}.
\]
Here $\nrm{r_{k_*}\sigma\hphi}\le\nrm{r_{k_*}\hpsi^\delta}+\nrm{r_{k_*}\he}\le(\tau+1)\delta$ by the definition of $k_*$, and $\nrm{\sigma^{-2\mu}\hphi}\le\varrho$. Lemma~\ref{lem:integrals}\,(i) gives $I_x(U)\le CU^{2/\alpha-1}e^{2(1-\theta)G_0U}$, and Lemma~\ref{lem:growth} together with Lemma~\ref{lem:calc}\,(iii) gives $\int_{u>U}|Q|^2\sigma^{4\mu}\le CU^{2/\alpha-1}e^{-2(\theta+2\mu)G_0U}$ for $U\ge U_0$; note that $\theta+2\mu>0$ also at $x=0$. We choose $U:=\Lg/((2\mu+1)G_0)$, so that $e^{(2\mu+1)G_0U}=\varrho/\delta$. Then $\delta e^{(1-\theta)G_0U}=\varrho e^{-(\theta+2\mu)G_0U}=\varrho^{\frac{1-\theta}{2\mu+1}}\delta^{\frac{2\mu+\theta}{2\mu+1}}$, and therefore the approximation term is bounded by $C(\tau+2)\varrho^{\frac{1-\theta}{2\mu+1}}\delta^{\frac{2\mu+\theta}{2\mu+1}}\Lg^{1/\alpha-1/2}$. Adding the two terms yields (i) and (ii).

\noindent\emph{Lower bound.} The reduction in the proof of Theorem~\ref{thm:lower} applies to $\W_\mu$. Let $U:=\Lg/((2\mu+1)G_0)$, $\Sigma:=\{\eta:U\le u(\eta)\le U+1\}$ and $\hphi:=a\,\overline{Q(x,\cdot)}e^{-i\eta t}\mathbf 1_\Sigma$. On $\Sigma$, Lemma~\ref{lem:growth}\,(i)--(iii) gives $\sigma^{-4\mu}|Q|^2\le\Cw^{4\mu}\Cs^2e^{4\mu G_0}e^{(4\mu-2\theta)G_0U}$, $\sigma^2|Q|^2\le\Cs^4e^{-2(1+\theta)G_0U}$ and $|Q|^2\ge c_Q^2e^{-2\theta G_0}e^{-2\theta G_0U}$. Let $a$ be the largest value with $\nrm{\sigma^{-2\mu}\hphi}\le\varrho$ and $\nrm{\sigma\hphi}\le\delta$. Since $\delta e^{G_0U}=\varrho e^{-2\mu G_0U}$, one has $a\ge c\,\varrho e^{(\theta-2\mu)G_0U}|\Sigma|^{-1/2}$; therefore $|c_\varphi(x,t)|\ge c\,a\,e^{-2\theta G_0U}|\Sigma|\ge c\,\varrho^{\frac{1-\theta}{2\mu+1}}\delta^{\frac{2\mu+\theta}{2\mu+1}}U^{1/\alpha-1/2}$, and $U\asymp\Lg$. This proves (iii).
\end{proof}

\begin{remark}\label{rem:saturation}
By Proposition~\ref{prop:gevrey}\,(i) and (iii), Landweber iteration with the discrepancy principle is order-optimal on $\W_\mu(\varrho,\delta)$ for every $\mu>0$; it shows no saturation, because the residual polynomials $(1-\lambda)^k$ satisfy $\sup_\lambda\lambda^{\upsilon}(1-\lambda)^k\le(\upsilon/k)^\upsilon$ for every $\upsilon>0$. At the inlet the rate is of H\"older type, $\delta^{2\mu/(2\mu+1)}$ up to the logarithmic factor. The accelerated iteration is order-optimal for $\mu<(\beta-1)/4$ by (ii) and (iii); our argument covers only this range, which agrees with the range in which optimal rates under the discrepancy principle were obtained in \cite{Kindermann2021} for H\"older source conditions; larger $\beta$ widens the range. For Tikhonov regularization combined with the discrepancy principle it is classical that the rates in the solution norm saturate at the order $\delta^{1/2}$ \cite{EHN1996}; the pointwise behaviour of the three methods for several $\mu$ is compared numerically in Section~\ref{sec:num}.
\end{remark}

\section{Numerical experiments}\label{sec:num}

\subsection{Setting and data}

\noindent We take $d_1=1.2$, $v_1=0.6$, $d_2=0.4$, $v_2=1.0$, $\ell=0.8$, $L=1.6$, $n_*=0.7$ and $s=1.25>(1+\alpha)/2$; then $\theta(0.4)=0.183$, $\theta(0.8)=0.366$ and $\theta(1.2)=0.683$. The main order is $\alpha=0.6$ ($G_0=1.778$), the second is $\alpha=0.9$, and $\alpha=0.3$ is added for the iteration counts. In accordance with Lemma~\ref{lem:energy}, $\sup\sigma=1$ was obtained on both grids below; hence $\omega=1$. We use $\beta=2$ and $\tau=1.1$ unless stated otherwise. Data-free quantities are computed by the quadrature of Appendix~\ref{app:C} on $0\le\eta\le10^{80}$, and quantities involving data on the FFT grid $t\in[-100,100)$ with $N=2^{16}$.

\begin{figure}[H]
\centering
\includegraphics[width=0.52\textwidth]{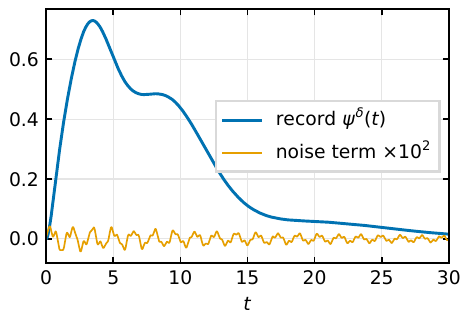}
\caption{Record of Example B. Blue: record $\psi^\delta(t)$ for $\delta=10^{-3}$; orange: noise term $b_0\,n_B(t)$ magnified by the factor $10^2$; $t$: time.}\label{fig:data}
\end{figure}

\noindent \emph{Example B (explicit record, unknown inlet).} The only input is the record (Fig.~\ref{fig:data})
\[
\psi^\delta(t)=\sum_{j=1}^4a_j\,t^{m_j}e^{-t/T_j}+b_0\,n_B(t),\qquad t>0,
\]
where
\begin{gather*}
(m_j)=(2,3,5,8),\qquad (a_j)=(0.7669,\,-0.463,\,0.1137,\,1.935\times10^{-4}),\\
(T_j)=(2.954,\,2.154,\,0.9656,\,1.086),\qquad b_0=3.467\times10^{-4},\\
n_B(t)=\sin(4.1t)e^{-t/20}+0.45\sin(9.4t+0.3)e^{-t/8}-0.25\sin(15.2t)e^{-t/40},
\end{gather*}
so that the noise term has norm $0.85\,\delta$ with $\delta=10^{-3}$. The coefficients were obtained by a least-squares fit, on $(0,80)$, to the simulated record of a smooth pulse-type inlet and rounded to four digits; the relative misfit of about $6\%$ is irrelevant, because only the formula is used as data, and the inlet that produces this record exactly is unknown. A regularized $H^s$ fit with discrepancy $\delta$ gives $\varrho_{\min}(\psi^\delta)=2.848$ for $\alpha=0.6$ ($2.777$ for $\alpha=0.9$; Remark~\ref{rem:useband}), and we use $\varrho=4.5$.

\noindent \emph{Example A (controlled benchmark).} The record $T\varphi_A+0.85\,\delta\,n/\nrm{n}$ is generated by the admissible inlet $\varphi_A(t)=te^{1-t}\mathbf 1_{t>0}+0.6\,(t-5)_+e^{1-(t-5)/1.5}$, which has kinks at $t=0$ and $t=5$ and $\nrm{\varphi_A}_{\Hs}=3.234$; we take $\varrho_A=5$, $n(t)=[\sin2.7t+0.6\sin(6.1t+1)+0.4\sin11.3t]e^{-t/30}\mathbf 1_{t>0}$ and $\delta=10^{-j/4}$, $j=4,\dots,32$. Since $\varphi_A$ is known, the true errors can be compared with the bands; reference values of $c_{\varphi_A}$ are computed on a grid sixteen times finer.

\subsection{Certified bands for the explicit record}

\begin{figure}[H]
\centering
\includegraphics[width=0.92\textwidth]{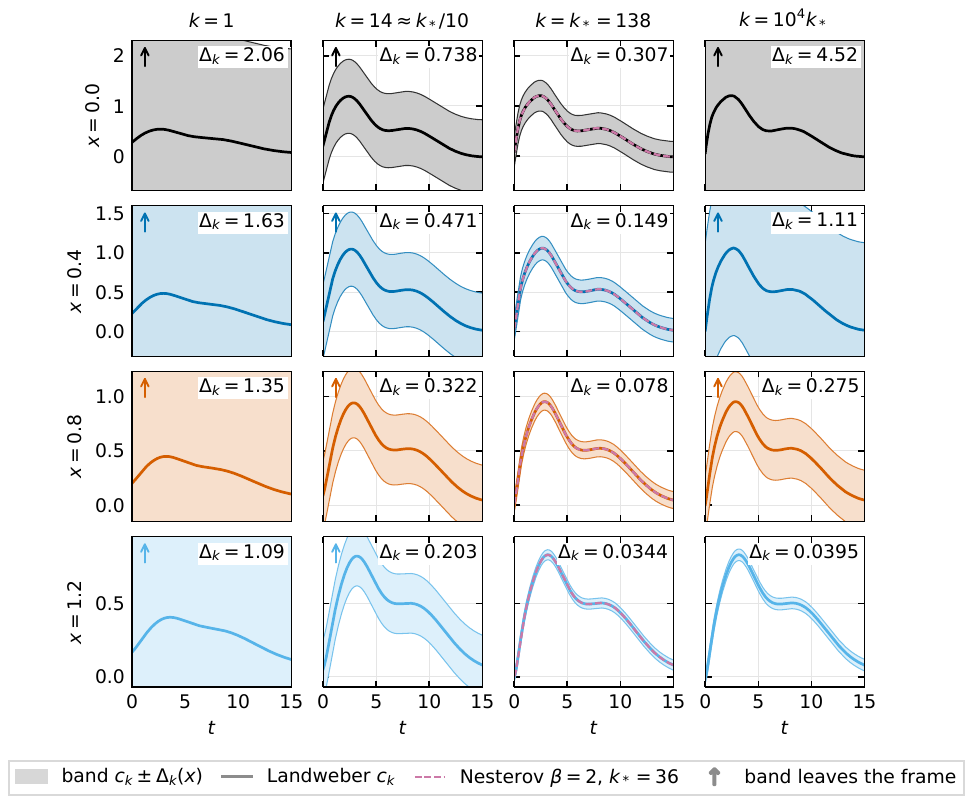}
\caption{Certified bands for Example B, $\alpha=0.6$. Columns: Landweber indices $k=1$, $k=14\approx k_*/10$, $k=k_*=138$ and $k=10^4k_*$, where $k_*$ is the discrepancy index ($\tau=1.1$); rows: depths $x=0$, $0.4$, $0.8$, $1.2$. Thick line: Landweber reconstruction $c_k(x,\cdot)$; shaded region with thin boundary lines: certified band $c_k(x,t)\pm\Delta_k(x)$, with the half-width $\Delta_k(x)$ printed in each panel; purple dashed line (column $k=k_*$): accelerated reconstruction ($\beta=2$) at its discrepancy index $k_*=36$; arrow: the band extends beyond the vertical range shown; $t$: time.}\label{fig:frames}
\end{figure}

\noindent For Example B with $\alpha=0.6$ the discrepancy principle stops Landweber iteration at $k_*=138$ and the accelerated iteration at $k_*=36$ ($253$ and $43$ for $\alpha=0.9$). Fig.~\ref{fig:frames} shows the bands $c_k\pm\Delta_k(x)$ for four Landweber indices, and Table~\ref{tab:bandsB} lists the half-widths at $k_*$.
\begin{enumerate}
\item At $k=1$ the band is dominated by the a priori term ($\Delta_1(0)=2.06$); at $k_*$ it is narrow at every depth ($\Delta_{k_*}(0)=0.307$, $\Delta_{k_*}(1.2)=0.034$); at $10^4k_*$ the amplified noise widens it again near the inlet ($4.52$ at $x=0$), whereas at $x=1.2$ it hardly changes ($0.040$). Hence semi-convergence is strongest upstream, where the amplification is largest.
\item The two reconstructions at their discrepancy indices are indistinguishable, and the accelerated band is slightly narrower at every depth.
\item The residual band $B_x$ is wider than $\Delta_{k_*}$ near the inlet and narrower downstream ($0.025$ against $0.034$ at $x=1.2$); consequently the intersected band of Remark~\ref{rem:useband}, which is at least as narrow as either band, is preferable. The flux bands behave in the same way.
\end{enumerate}

\begin{table}[H]
\centering\small
\caption{Example B, $\alpha=0.6$: half-widths at the discrepancy index (Landweber $k_*=138$, Nesterov $k_*=36$) and residual band $B_x$ of Theorem~\ref{thm:band}\,(iv) for Landweber iteration.}\label{tab:bandsB}
\begin{tabular}{ccccccc}
\toprule
$x$ & $\Delta_{k_*}$ LW & $\Delta_{k_*}$ Nest. & $B_x$ LW & $\Delta^{(1)}_{k_*}$ LW & $\Delta^{(1)}_{k_*}$ Nest. & $B^{(1)}_x$ LW \\
\midrule
0.0 & 0.3069 & 0.2773 & 0.4195 & 0.7045 & 0.6693 & 1.103 \\
0.4 & 0.1494 & 0.1299 & 0.1762 & 0.3061 & 0.2792 & 0.4310 \\
0.8 & 0.0780 & 0.0655 & 0.0769 & 0.1472 & 0.1300 & 0.1847 \\
1.2 & 0.0344 & 0.0280 & 0.0254 & 0.0853 & 0.0715 & 0.0831 \\
1.4 & 0.0234 & 0.0189 & 0.0150 & 0.0560 & 0.0460 & 0.0475 \\
\bottomrule
\end{tabular}
\end{table}

\subsection{Semi-convergence of the half-widths}

\begin{figure}[H]
\centering
\includegraphics[width=0.82\textwidth]{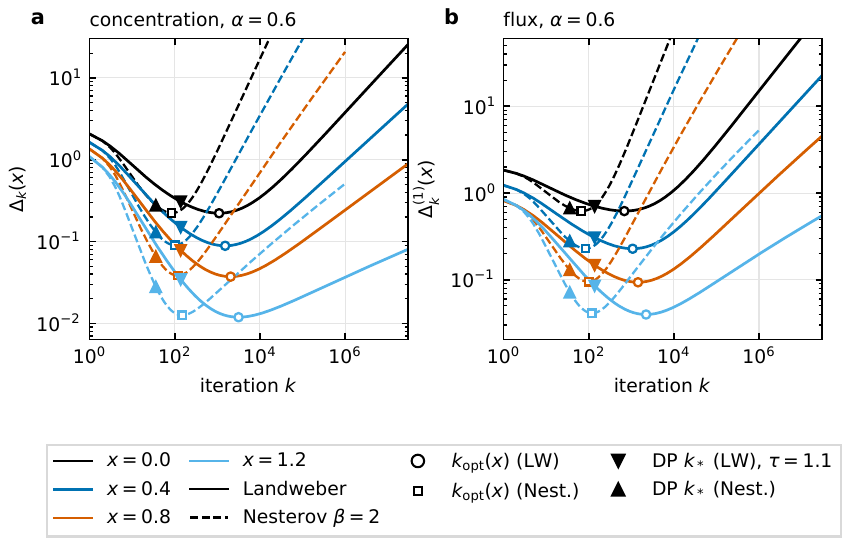}
\caption{Semi-convergence of the half-widths for Example B ($\alpha=0.6$, $\delta=10^{-3}$, $\varrho=4.5$): (a) $\Delta_k(x)$ (concentration) and (b) $\Delta^{(1)}_k(x)$ (flux) versus the iteration index $k$ at the depths $x=0$, $0.4$, $0.8$, $1.2$ (colours). Solid: Landweber iteration (LW); dashed: accelerated iteration with $\beta=2$ (Nest.). Open circles and open squares: minimisers $k_{\rm opt}(x)$ of the half-width for LW and Nest.; filled downward and upward triangles: discrepancy indices $k_*$ (DP, $\tau=1.1$) of LW and Nest.}\label{fig:semi}
\end{figure}

\noindent Fig.~\ref{fig:semi} shows $k\mapsto\Delta_k(x)$ and $\Delta^{(1)}_k(x)$ for Example B with $\alpha=0.6$. For Landweber iteration the minimiser grows with the depth, from $k_{\rm opt}(0)=1102$ to $k_{\rm opt}(1.2)=3156$, and the minimum is flat: $\Delta_k(0.4)\le1.2\min_k\Delta_k(0.4)$ for $398\le k\le5957$. The accelerated iteration attains minimal widths within $6\%$ of the Landweber values at $k_{\rm opt}=84$ to $150$, that is, at about $2.6\sqrt{k_{\rm opt}^{\rm LW}}$. For $\alpha=0.9$ the picture is the same, with $k_{\rm opt}(0.4)=4848$ (Landweber) and $178$ (accelerated) and minimal widths $0.0998$ and $0.1015$. The discrepancy principle stops before the data-free minimiser ($k_*=138<k_{\rm opt}$), as can be expected for a record that is smoother than the worst case, and $\Delta_{k_*}(0.4)=1.68\min_k\Delta_k(0.4)$; this is the effect discussed in Remark~\ref{rem:dphyp}\,(iv).

\subsection{Iteration counts and computing time}

\begin{figure}[H]
\centering
\includegraphics[width=0.82\textwidth]{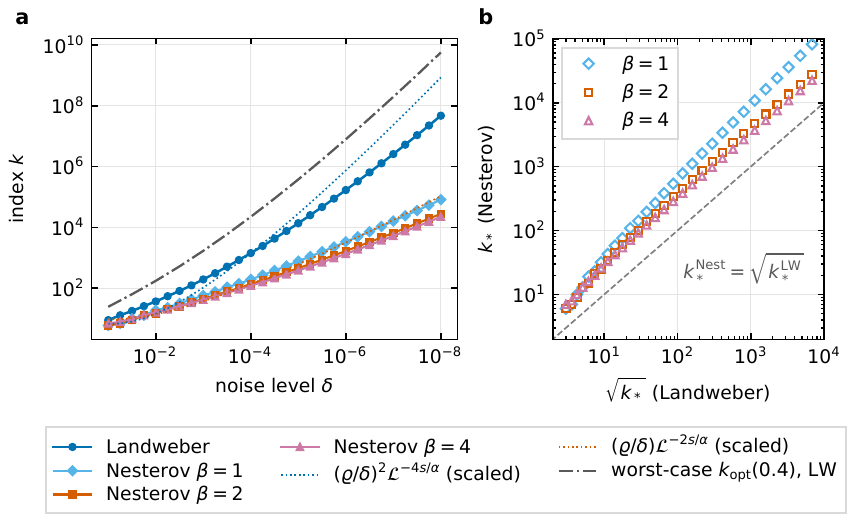}
\caption{Iteration counts for Example A, $\alpha=0.6$, discrepancy principle (DP) with $\tau=1.1$. (a) Discrepancy indices versus the noise level $\delta$ for Landweber iteration (LW) and the accelerated (Nesterov) iteration with $\beta=1,2,4$; dotted: the shapes $(\varrho/\delta)^2\Lg^{-4s/\alpha}$ and $(\varrho/\delta)\Lg^{-2s/\alpha}$, $\Lg=\ln(\varrho/\delta)$, of the bounds of Theorem~\ref{thm:dp}\,(i), scaled to the computed indices at $\delta=10^{-4}$; dash-dotted: data-free minimiser $k_{\rm opt}(0.4)$ of the Landweber half-width. (b) Accelerated indices $k_*^{\rm Nest}$ versus $\sqrt{k_*^{\rm LW}}$; dashed: $k_*^{\rm Nest}=\sqrt{k_*^{\rm LW}}$.}\label{fig:counts}
\end{figure}

\noindent Table~\ref{tab:counts} and Fig.~\ref{fig:counts} report $k_*$ for Example A. For $\alpha=0.6$ and $\delta=10^{-8}$, Landweber iteration needs $4.7\times10^7$ steps and the accelerated iteration $2.8\times10^4$; the accelerated index stays within a factor of about four of $\sqrt{k_*^{\rm LW}}$, in agreement with the two bounds of Theorem~\ref{thm:dp}\,(i). Among $\beta\in\{1,2,4\}$, larger $\beta$ gives smaller indices for small $\delta$. The counts grow strongly with $\alpha$; this is consistent with the factor $\Lg^{-4s/\alpha}$ in Theorem~\ref{thm:dp}\,(i), which is very small for small $\alpha$. The a priori index of Corollary~\ref{cor:optimal}\,(i) is of limited use at moderate noise levels: $(\varrho/\delta)^2\Lg^{-4s/\alpha}<1$, so that $k(\delta)=1$, for $\alpha=0.3$ and all $\delta\ge10^{-6}$ and for $\alpha=0.6$ and $\delta\ge10^{-3}$, whereas $k_{\rm opt}(0.4)$ ranges from $50$ to $2.6\times10^4$ for $\alpha=0.3$ and from $176$ to $1708$ for $\alpha=0.6$; hence the constant omitted in $k(\delta)$ matters, while the discrepancy principle avoids this difficulty.

\noindent On one core ($N=2^{16}$), the closed-form branch of Algorithm~\ref{alg:main} needs $0.012$ to $0.017$\,s for $k_*$ between $138$ and $13807$. The forward--adjoint loop with FFT multipliers, which agrees with the closed form to $2\times10^{-12}$, needs $18.6$\,s for the $13807$ Landweber steps at $\delta=10^{-5}$ and $0.87$\,s for the $457$ accelerated steps. Thus, for solvers in the physical domain, the acceleration reduces the cost by more than an order of magnitude.

\begin{table}[H]
\centering\small
\caption{Discrepancy indices $k_*$ ($\tau=1.1$) for Example A: Landweber (LW) and accelerated iteration (Nest., $\beta=2$ unless stated).}\label{tab:counts}
\begin{tabular}{c cccc cc cc}
\toprule
 & \multicolumn{4}{c}{$\alpha=0.6$} & \multicolumn{2}{c}{$\alpha=0.3$} & \multicolumn{2}{c}{$\alpha=0.9$} \\
\cmidrule(lr){2-5}\cmidrule(lr){6-7}\cmidrule(lr){8-9}
$\delta$ & LW & $\beta=1$ & $\beta=2$ & $\beta=4$ & LW & Nest. & LW & Nest. \\
\midrule
$10^{-2}$ & 37 & 19 & 15 & 16 & 33 & 17 & 38 & 15 \\
$10^{-3}$ & 196 & 58 & 45 & 42 & 81 & 37 & 335 & 52 \\
$10^{-4}$ & 1437 & 196 & 139 & 122 & 222 & 78 & 4163 & 203 \\
$10^{-5}$ & 13807 & 783 & 457 & 385 & 721 & 162 & 70784 & 893 \\
$10^{-6}$ & 169719 & 3396 & 1676 & 1354 & 2753 & 358 & 1518374 & 4168 \\
$10^{-7}$ & 2582345 & 16254 & 6625 & 5270 & -- & -- & -- & -- \\
$10^{-8}$ & 47228717 & 82173 & 27951 & 22472 & -- & -- & -- & -- \\
\bottomrule
\end{tabular}
\end{table}

\subsection{The discrepancy principle and the two bands}

\begin{figure}[H]
\centering
\includegraphics[width=0.86\textwidth]{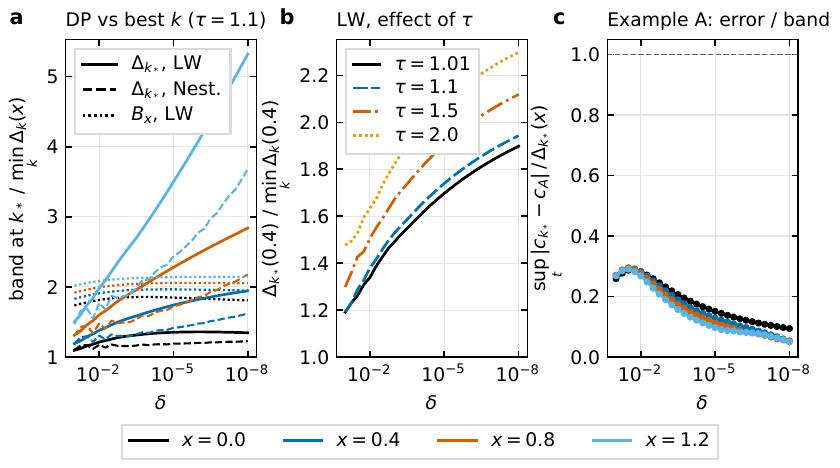}
\caption{Discrepancy principle (DP) for Example A, $\alpha=0.6$, at the depths $x=0$, $0.4$, $0.8$, $1.2$ (colours). (a) Half-width at the discrepancy index $k_*$ ($\tau=1.1$) divided by $\min_k\Delta_k(x)$: data-free half-width $\Delta_{k_*}(x)$ of Landweber iteration (LW, solid) and of the accelerated iteration ($\beta=2$, Nest., dashed), and residual band $B_x$ of Theorem~\ref{thm:band}\,(iv) for LW (dotted). (b) The ratio $\Delta_{k_*}(0.4)/\min_k\Delta_k(0.4)$ for LW and $\tau\in\{1.01,1.1,1.5,2\}$. (c) True error $\sup_t|c_{k_*}(x,t)-c_A(x,t)|$ of LW, where $c_A=c_{\varphi_A}$, divided by $\Delta_{k_*}(x)$; dashed: level $1$.}\label{fig:dp}
\end{figure}

\noindent Fig.~\ref{fig:dp} summarises the discrepancy principle for Example A with $\alpha=0.6$ and $10^{-8}\le\delta\le10^{-1}$.
\begin{enumerate}
\item The ratio $\Delta_{k_*}(x)/\min_k\Delta_k(x)$ for Landweber iteration lies between $1.10$ and $1.36$ at $x=0$, but it drifts upwards with decreasing $\delta$ downstream and reaches $5.3$ at $x=1.2$ (at most $3.7$ for the accelerated iteration). In contrast, the residual band stays between $1.73$ and $2.14$ times $\min_k\Delta_k(x)$ at all four depths. This agrees with Theorem~\ref{thm:dp}\,(iv) and Remark~\ref{rem:dphyp}\,(iv), and it supports the use of the intersected band.
\item Larger $\tau$ stops earlier ($k_*=187086$ for $\tau=1.01$ and $86538$ for $\tau=2$ at $\delta=10^{-6}$) and widens the data-free band at $k_*$ moderately; at $x=0.4$ the factor between $\tau=1.01$ and $\tau=2$ is at most $1.25$.
\item For both iterations, all $\delta$ and all four depths, the true error $\sup_t|c_{k_*}-c_{\varphi_A}|$ is at most $0.31\,\Delta_{k_*}(x)$, and the same bound holds for the flux; hence every certified band contains the corresponding true quantity, that is, the true concentration or the true flux generated by $\varphi_A$. The Landweber residual decreased monotonically in all runs.
\end{enumerate}

\subsection{Rates and efficiency}

\begin{figure}[H]
\centering
\includegraphics[width=0.86\textwidth]{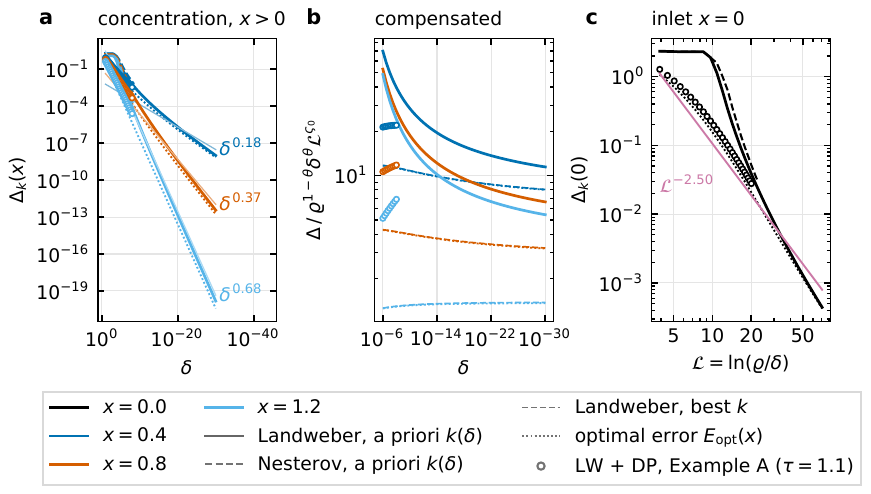}
\caption{Data-free half-widths of the concentration versus the noise level $\delta$ ($\varrho=\varrho_A$, $\alpha=0.6$). (a) Depths $x=0.4$, $0.8$, $1.2$ (colours): Landweber iteration at the a priori index $k(\delta)$ of Corollary~\ref{cor:optimal}\,(i) (solid), accelerated iteration ($\beta=2$) at its a priori index (dashed) and optimal error $E_{\rm opt}(x)$ of \eqref{eq:Eopt} (dotted); thin lines: reference slopes $\delta^{\theta(x)}$ with the value of $\theta(x)$ printed. (b) The same quantities and Landweber iteration at the best index (short dashes), divided by the predicted rate $\varrho^{1-\theta}\delta^{\theta}\Lg^{\varsigma_0}$, for $\delta\le10^{-6}$. (c) Inlet $x=0$ versus $\Lg=\ln(\varrho/\delta)$, with the reference slope $\Lg^{-2.50}$ (purple). Open circles: Landweber iteration stopped by the discrepancy principle ($\tau=1.1$) for the data of Example A.}\label{fig:rates}
\end{figure}

\noindent Fig.~\ref{fig:rates} shows the data-free half-widths for $10^{-30}\le\delta\le10^{-1}$ with $\varrho=\varrho_A$. The slopes of $\log\Delta_{k(\delta)}(x)$ fitted over $10^{-30}\le\delta\le10^{-20}$ are $0.231$, $0.403$ and $0.698$ at $x=0.4$, $0.8$ and $1.2$; the local slope $\theta-\varsigma_0/\Lg$ of the predicted rate at $\delta=10^{-30}$ equals $0.215$, $0.387$ and $0.685$. The best index and the optimal error give $0.226$, $0.395$ and $0.685$, and the compensated curves level off. For the flux the fitted slopes are $0.211$, $0.381$ and $0.676$, against $0.201$, $0.373$ and $0.671$. At the inlet the half-widths follow $\Lg^{-\epsilon_0}=\Lg^{-2.5}$ (and $\Lg^{-1.5}$ for the flux).

\noindent For illustration we compare with the optimal worst-case error. The proof of Theorem~\ref{thm:lower} bounds $\inf_{\mathcal M}e_{x,t}(\mathcal M)$ below by the modulus $\sup\{|c_\varphi(x,t)|:\varphi\in\Hs\text{ real},\ \nrm{\varphi}_{\Hs}\le\varrho,\ \nrm{T\varphi}\le\delta\}$, which optimal recovery theory \cite{MelkmanMicchelli1979} identifies with the optimal error
\begin{equation}\label{eq:Eopt}
E_{\rm opt}(x)^2=\frac{1}{2\pi}\min_{\vartheta\in[0,1]}\int_\R\frac{|Q(x,\eta)|^2}{\vartheta\,\delta^{-2}\sigma(\eta)^2+(1-\vartheta)\,\varrho^{-2}(1+\eta^2)^s}\dd\eta
\end{equation}
(with $Q_1$ for the flux); no result of this paper depends on \eqref{eq:Eopt}. At its best index, the Landweber band is within $9\%$ of $E_{\rm opt}(x)$ for the concentration and within $10\%$ for the flux, for all $0\le x\le1.5$ and $10^{-30}\le\delta\le10^{-1}$; at the depths $x\in\{0,0.4,0.8,1.2\}$ the accelerated iteration is within $8\%$ and $9\%$, respectively, where its index could be computed ($k\le10^6$). At the a priori index the ratio reaches about $360$ for the concentration and $100$ for the flux, near $x=1.5$ and $\delta=10^{-4}$, and decreases to about $5$ at $\delta=10^{-30}$; again, the constant in $k(\delta)$ matters.

\subsection{Preconditioning and saturation}

\noindent For the preconditioned iteration of Remark~\ref{rem:precond} ($\omega_r=1$ here), the Landweber discrepancy index for Example A at $\delta=10^{-6}$ drops from $169719$ to $1801$ for $r=0.5$ and to $29$ for $r=1$; for Example B it drops from $138$ to $23$ and $14$. For $r=0.5$ the half-widths at $k_*$ are mostly slightly smaller than without preconditioning, for instance $\Delta_{k_*}(0.4)=0.118$ instead of $0.149$ for Example B; at $\delta=10^{-2}$ they are slightly larger near the inlet ($0.70$ instead of $0.60$ for Example A). For $r=1$ the band deteriorates at moderate noise: $\Delta_{k_*}(0)=17.3$ instead of $0.60$ for Example A at $\delta=10^{-2}$, and $2.60$ instead of $0.31$ for Example B.

\noindent For the saturation test we take inlets with $\hphi=\sigma^{2\mu}\widehat w$, $w(t)=t^2e^{-t}$ normalized, $\mu\in\{0.25,0.5,1,2\}$, and compare Landweber iteration, the accelerated iteration with $\beta\in\{2,6\}$ and Tikhonov regularization, all stopped by the discrepancy principle; Table~\ref{tab:sat} lists the slopes of the errors fitted over $10^{-12}\le\delta\le10^{-5}$. The observations concern this particular inlet.
\begin{enumerate}
\item The Landweber slopes are at least the order-optimal exponent $(2\mu+\theta)/(2\mu+1)$ of Proposition~\ref{prop:gevrey} for every $\mu$ and approach it for $\mu=2$ ($0.820$ against $0.800$ at $x=0$); a single inlet may converge faster than the worst case.
\item The Tikhonov slopes stay near $0.59$ at $x=0$ and $0.68$ at $x=0.4$ for every $\mu$; for $\mu\ge1$ they are below the order-optimal exponent, which shows saturation.
\item The accelerated iteration with $\beta=2$ shows slopes above the order-optimal exponent also for $\mu>(\beta-1)/4$. This does not contradict the restriction in Proposition~\ref{prop:gevrey}\,(ii) and \cite{Kindermann2021}, which concerns the worst case over the class, not an individual inlet.
\end{enumerate}

\begin{table}[H]
\centering\small
\caption{Saturation test: fitted slopes of the discrepancy-principle errors ($10^{-12}\le\delta\le10^{-5}$, $\alpha=0.6$) and the order-optimal exponent.}\label{tab:sat}
\begin{tabular}{ccccccc}
\toprule
$\mu$ & $x$ & $\frac{2\mu+\theta}{2\mu+1}$ & Landweber & Nest. $\beta=2$ & Nest. $\beta=6$ & Tikhonov \\
\midrule
0.25 & 0.0 & 0.333 & 0.565 & 0.596 & 0.555 & 0.600 \\
0.25 & 0.4 & 0.455 & 0.623 & 0.691 & 0.614 & 0.687 \\
0.5 & 0.0 & 0.500 & 0.645 & 0.765 & 0.635 & 0.598 \\
0.5 & 0.4 & 0.592 & 0.693 & 0.840 & 0.684 & 0.686 \\
1.0 & 0.0 & 0.667 & 0.736 & 0.837 & 0.779 & 0.593 \\
1.0 & 0.4 & 0.728 & 0.774 & 0.894 & 0.822 & 0.682 \\
2.0 & 0.0 & 0.800 & 0.820 & 0.904 & 0.929 & 0.589 \\
2.0 & 0.4 & 0.837 & 0.844 & 0.943 & 0.940 & 0.680 \\
\bottomrule
\end{tabular}
\end{table}

\subsection{Verification}

\noindent Lemma~\ref{lem:energy} held on $300$ random parameter sets ($0.05<\alpha<0.99$) without violation, and the propagator agreed with an independent numerical solution of \eqref{eq:system} to $6\times10^{-12}$. The residual polynomials satisfied $|r_k|\le1$ and $\min r_k\ge-0.132$ on the FFT grid ($k\le5000$), and \eqref{eq:rk} agreed with Kindermann's Gegenbauer representation to $10^{-14}$. The extremal pair of Theorem~\ref{thm:band}\,(ii), built on the FFT grid for three choices of $(x,k,t)$, attained $\Delta_k(x)$ to a relative accuracy of $4\times10^{-8}$, and its inlet put at most $0.16\%$ of its squared norm on $t<0$. Halving or doubling the quadrature density changed the half-widths by less than $3\times10^{-7}$, and doubling $T_0$ or $N$ changed $\varrho_{\min}$ by less than $0.1\%$ and $k_*$ by at most $0.07\%$.

\section{Conclusions}\label{sec:concl}

\noindent For Landweber iteration and its Nesterov-accelerated variant applied to the sideways problem of the time-fractional advection--dispersion equation in a two-layer medium, an energy flux of constant sign shows that the forward operator has norm one, so that the unit step size is admissible. Every step comes with a certified pointwise band for concentration and flux whose data-free half-width is the worst-case error of that step, valid also for data-driven stopping. Stopped by the discrepancy principle, both iterations are order-optimal at every depth with one stopping index; for $\beta>1$ the bound on the index of the accelerated variant is about the square root of that of Landweber iteration, and under Gevrey-type smoothness Landweber iteration does not saturate.

\noindent The bands require the a priori bound $\varrho$ and the index $s$, the worst cases are in general non-causal, so that bands may be conservative for causal inlets, and the constants degenerate as $\tau\downarrow1$, as $x\uparrow L$ and, for the lower bounds, as $x\uparrow\ell$. The Fourier diagonalisation relies on homogeneous layers and the whole time axis. Natural extensions are projected Landweber iteration for nonnegative concentrations, the identification of transport coefficients by nonlinear Landweber-type iterations, and layered geometries in two and three space dimensions.



\appendix
\section{Proofs of the propagator bounds}\label{app:A}

\noindent For $w\in\C\setminus(-\infty,0)$ the principal square root satisfies
\begin{equation}\label{eq:resqrt}
\re\sqrt w=\Big(\frac{|w|+\re w}{2}\Big)^{1/2}.
\end{equation}

\begin{proof}[Proof of Lemma~\ref{lem:roots}]
(i) Put $\mathfrak g(w):=\re\sqrt w$. If $w_1,w_2$ and $w_1+w_2$ lie in the closed right half-plane, then $|w_1+w_2|\le|w_1|+|w_2|$, and \eqref{eq:resqrt} gives $\mathfrak g(w_1+w_2)^2\le\mathfrak g(w_1)^2+\mathfrak g(w_2)^2\le(\mathfrak g(w_1)+\mathfrak g(w_2))^2$; hence $\mathfrak g$ is subadditive there. If moreover $b\ge0$ and $\re w\ge0$, then $|w+b|^2=|w|^2+2b\re w+b^2$ is at least $|w|^2$ and at least $b^2$; consequently $|w+b|+\re(w+b)\ge|w|+\re w$ and $|w+b|+\re(w+b)\ge2b$, so that $\mathfrak g(w+b)\ge\max\{\mathfrak g(w),\sqrt b\}$. We apply these facts to $w=4d_jz(\eta)$ and $b=v_j^2$. Since $\sqrt w=2\sqrt{d_j}\,u\,e^{i\sgn(\eta)\alpha\pi/4}$, one has $\mathfrak g(w)=2\sqrt{d_j}\cos(\alpha\pi/4)\,u$, and we obtain
\[
\max\{v_j,\ 2\sqrt{d_j}\cos(\alpha\pi/4)\,u\}\le\re\Xi_j\le v_j+2\sqrt{d_j}\cos(\alpha\pi/4)\,u .
\]
Subtracting $v_j$ and dividing by $2d_j$ yields (i), because $\re\kappa_j=(\re\Xi_j-v_j)/(2d_j)$.

\noindent (ii) The inequality $|\Xi_j|^2=|v_j^2+4d_jz|\ge\max\{v_j^2,4d_ju^2\}$ was shown in (i). From $(\Xi_j-v_j)(\Xi_j+v_j)=4d_jz$ we obtain $\kappa_j=2z/(\Xi_j+v_j)$, and $|\Xi_j+v_j|^2=|\Xi_j|^2+2v_j\re\Xi_j+v_j^2\ge|\Xi_j|^2\ge4d_ju^2$; hence $|\kappa_j|\le2u^2/(2\sqrt{d_j}u)=u/\sqrt{d_j}$ for $u>0$, and the case $u=0$ is trivial. The bound $\re\Xi_j\ge v_j$ was shown in (i), and it gives $\re\kappa_j^+=(\re\Xi_j+v_j)/(2d_j)\ge v_j/d_j$.

\noindent (iii) For $\eta=0$ one has $\varpi=1$, and $\varpi(-\eta)=\overline{\varpi(\eta)}$; we may therefore assume $\eta>0$. Then $z=u^2e^{i\alpha\pi/2}$ with $0<\alpha\pi/2<\pi/2$, and adding $v_j^2>0$ to the nonzero number $4d_jz$ of argument $\alpha\pi/2$ yields $\arg(v_j^2+4d_jz)\in(0,\alpha\pi/2)$; hence $\arg\Xi_j\in(0,\alpha\pi/4)$. For the same reason $\arg(\Xi_2+v_2)\in(0,\alpha\pi/4)$, and therefore $\arg\kappa_2=\arg(2z)-\arg(\Xi_2+v_2)\in(\alpha\pi/4,\alpha\pi/2)$. Consequently $\arg(v_1/\Xi_1)\in(-\alpha\pi/4,0)$ and $\arg(\kappa_2/\Xi_1)\in(0,\alpha\pi/2)$. Both terms of $\varpi=v_1/\Xi_1+2d_1n_*\kappa_2/\Xi_1$ are nonzero with arguments in $(-\pi/2,\pi/2)$; hence both have positive real parts, and $\re\varpi>0$. By (ii), we get
\[
|\varpi|\le\frac{v_1}{|\Xi_1|}+\frac{2d_1n_*|\kappa_2|}{|\Xi_1|}\le1+\frac{2d_1n_*\,u/\sqrt{d_2}}{2\sqrt{d_1}\,u}=1+n_*\sqrt{d_1/d_2}.
\]
Finally, $|1-\varpi|^2=|1+\varpi|^2-4\re\varpi<|1+\varpi|^2$ gives $|\wM|\le|\wP|$; moreover $|\wP|\le(1+|\varpi|)/2\le\Cw/2$ and $|\wP|\ge\re\wP=(1+\re\varpi)/2>1/2$.
\end{proof}

\begin{proof}[Proof of Lemma~\ref{lem:growth}]
For $h\ge0$ put $E(h):=e^{-(\kappa_1+\kp)h}=e^{-\Xi_1h/d_1}$. By Lemma~\ref{lem:roots}\,(i)--(ii), $\re\Xi_1/d_1=2\re\kappa_1+v_1/d_1$ is at least $v_1/d_1$ and at least $2\re\kappa_1$; hence
\begin{equation}\label{eq:Eh}
|E(h)|\le\min\{e^{-v_1h/d_1},\,e^{-2h\re\kappa_1}\}.
\end{equation}
For $0\le x\le\ell$ and $h=\ell-x$, formulas \eqref{eq:P} and \eqref{eq:dP} read
\begin{equation}\label{eq:PE}
P(x,\eta)=e^{\kappa_2(L-\ell)+\kappa_1h}\big[\wP+\wM E(h)\big],\qquad
\partial_xP(x,\eta)=-e^{\kappa_2(L-\ell)+\kappa_1h}\big[\kappa_1\wP-\kp\wM E(h)\big].
\end{equation}
Since $|\wM|\le|\wP|$, \eqref{eq:Eh} yields
\begin{equation}\label{eq:bracket}
|\wP|\big(1-e^{-v_1h/d_1}\big)\le\big|\wP+\wM E(h)\big|\le2|\wP| .
\end{equation}
We also recall that $(L-\ell)\gamma_2+\ell\gamma_1=G_0$, that $(L-\ell)\gamma_2+(\ell-x)\gamma_1=G(x)$ for $x\le\ell$, and that $G_0-G(x)=\theta(x)G_0$.

\noindent (i) By \eqref{eq:PE} with $x=0$, $|P(0,\eta)|=e^{(L-\ell)\re\kappa_2+\ell\re\kappa_1}|\wP+\wM E(\ell)|$. The upper bounds $\re\kappa_j\le\gamma_ju$ and $2|\wP|\le\Cw$ give $|P(0,\eta)|\le\Cw e^{G_0u}$. The lower bounds $\re\kappa_j\ge\gamma_ju-v_j/(2d_j)$, \eqref{eq:bracket} and $|\wP|>1/2$ give $|P(0,\eta)|\ge e^{G_0u-\Upsilon}\chi_0/2$. The bounds on $\sigma=1/|P(0,\cdot)|$ follow, and $\sigma\le1$ is Lemma~\ref{lem:energy}\,(iii).

\noindent (ii) For $x\le\ell$, \eqref{eq:PE} and \eqref{eq:bracket} give $|P(x,\eta)|\le e^{G(x)u}\,2|\wP|\le\Cw e^{G(x)u}$; for $x\ge\ell$ one has $|P(x,\eta)|=e^{(L-x)\re\kappa_2}\le e^{G(x)u}$. For $Q$ we use, for $x\le\ell$, 
\begin{equation}\label{eq:QE}
Q(x,\eta)=e^{-\kappa_1x}\,\frac{\wP+\wM E(\ell-x)}{\wP+\wM E(\ell)},\qquad
Q_1(x,\eta)=-e^{-\kappa_1x}\,\frac{\kappa_1\wP-\kp\wM E(\ell-x)}{\wP+\wM E(\ell)},
\end{equation}
and, for $x\ge\ell$, $Q(x,\eta)=e^{-\kappa_2(x-\ell)-\kappa_1\ell}/[\wP+\wM E(\ell)]$. By \eqref{eq:bracket} the denominator has modulus at least $|\wP|\chi_0$. For $x\le\ell$ we obtain $|Q|\le(2/\chi_0)e^{-x\re\kappa_1}\le(2/\chi_0)e^{xv_1/(2d_1)}e^{-\gamma_1xu}\le\Cs e^{-\theta(x)G_0u}$, since $\gamma_1x=\theta(x)G_0$ and $xv_1/(2d_1)\le\Upsilon$. For $x\ge\ell$ we obtain
\[
|Q|\le(2/\chi_0)e^{(x-\ell)v_2/(2d_2)+\ell v_1/(2d_1)}e^{-[(x-\ell)\gamma_2+\ell\gamma_1]u}\le\Cs e^{-\theta(x)G_0u},
\]
since $(x-\ell)\gamma_2+\ell\gamma_1=\theta(x)G_0$. Together with $|Q|\le1$ from Lemma~\ref{lem:energy}\,(iv), this proves (ii).

\noindent (iii) For $x<\ell$, \eqref{eq:QE}, \eqref{eq:bracket} and $\re\kappa_1\le\gamma_1u$ give
\[
|Q(x,\eta)|\ge e^{-x\re\kappa_1}\,\frac{|\wP|\big(1-e^{-v_1(\ell-x)/d_1}\big)}{2|\wP|}\ge c_Q(x)\,e^{-\theta(x)G_0u}.
\] For $\ell\le x<L$, the formula for $Q$, the bound $|\wP+\wM E(\ell)|\le2|\wP|\le\Cw$ and $\re\kappa_j\le\gamma_ju$ give $|Q|\ge\Cw^{-1}e^{-\theta(x)G_0u}$.

\noindent (iv) For $x\le\ell$, \eqref{eq:PE} gives $|\partial_xP|\le e^{G(x)u}|\wP|(|\kappa_1|+|\kp|)\le e^{G(x)u}(\Cw/2)(2u/\sqrt{d_1}+v_1/d_1)\le C_1(1+u)e^{G(x)u}$, by Lemma~\ref{lem:roots}\,(ii) and $|\kp|\le|\kappa_1|+v_1/d_1$. For $x>\ell$, $|\partial_xP|=|\kappa_2||P|\le(u/\sqrt{d_2})e^{G(x)u}$. In the same way, \eqref{eq:QE} gives $|Q_1|\le\chi_0^{-1}(2u/\sqrt{d_1}+v_1/d_1)e^{-x\re\kappa_1}\le C_2(1+u)e^{-\theta(x)G_0u}$ for $x\le\ell$, and $|Q_1|=|\kappa_2||Q|\le(u/\sqrt{d_2})\Cs e^{-\theta(x)G_0u}$ for $x>\ell$.

\noindent (v) Let $0\le x<\ell$ and $h=\ell-x>0$. Choose $u_1(x)\ge1$ such that $\gamma_1u\ge2v_1/d_1$ and $e^{-h\gamma_1u}\le1/4$ for $u\ge u_1(x)$. For such $u$, Lemma~\ref{lem:roots}\,(i) gives $|\kappa_1|\ge\re\kappa_1\ge\gamma_1u/2\ge v_1/d_1$; hence $|\kp|\le2|\kappa_1|$, and \eqref{eq:Eh} gives $|E(h)|\le e^{-h\gamma_1u}\le1/4$. Therefore $|\kappa_1\wP-\kp\wM E(h)|\ge|\wP|(|\kappa_1|-2|\kappa_1|/4)=|\wP||\kappa_1|/2$, and \eqref{eq:QE} with \eqref{eq:bracket} yields $|Q_1|\ge e^{-x\re\kappa_1}|\kappa_1|/4\ge(\gamma_1u/8)\,e^{-\theta(x)G_0u}$. For $\ell\le x<L$ one has $Q_1=-\bar n\kappa_2Q$ with $\bar n=n_*$ at $x=\ell$ and $\bar n=1$ for $x>\ell$ (Proposition~\ref{prop:repr}). If $u\ge u_1(x):=\max\{1,v_2/(d_2\gamma_2)\}$, then $|\kappa_2|\ge\re\kappa_2\ge\gamma_2u/2$, and (iii) gives $|Q_1|\ge\min\{n_*,1\}\,(\gamma_2u/2)\,\Cw^{-1}e^{-\theta(x)G_0u}$.
\end{proof}

\section{Technical lemmas and proofs for Section~\ref{sec:rates}}\label{app:B}

\noindent Throughout this appendix, $m_0:=2/\alpha-1-4s/\alpha$, and constants follow the convention of Section~\ref{sec:rates}.

\begin{lemma}\label{lem:calc}
The following statements hold.
\begin{enumerate}
\item For every Borel function $f\ge0$ on $[0,\infty)$, $\int_\R f(|\eta|^{\alpha/2})\dd\eta=\frac4\alpha\int_0^\infty f(u)\,u^{2/\alpha-1}\dd u$.
\item Let $\Pi:\R\to[0,\infty)$ be Borel with $\Pi(v)\le C_\Pi\min\{e^{a_1v},e^{-a_2v}\}$ for some $a_1,a_2>0$, and let $m\in\R$. Then, for every $U\ge0$,
\begin{gather*}
\int_0^\infty\Pi(u-U)(1+u)^m\dd u\le C_\Pi\,c_m\,(1+U)^m,\\ \text{where}\  c_m:=\int_\R\min\{e^{a_1v},e^{-a_2v}\}(1+|v|)^{|m|}\dd v<\infty .
\end{gather*}
\item Let $c>0$ and $m\in\R$. Then $\int_U^\infty e^{-cu}u^m\dd u\le(2/c)\,U^me^{-cU}$ for $U\ge\max\{1,2m/c\}$, and $\int_0^Ue^{cu}u^m\dd u\le U^me^{cU}/c$ for $U>0$ and $m\ge0$.
\item $u^{2/\alpha-1}(1+u^{4/\alpha})^{-s}\le2^{|m_0|}(1+u)^{m_0}$ and $(1+u^{4/\alpha})^{s/2}\le(1+u)^{2s/\alpha}$ for $u\ge0$.
\end{enumerate}
\end{lemma}

\begin{proof}
(i) is the substitution $\eta=\pm u^{2/\alpha}$. (ii) Substitute $u=U+v$ and use $(1+U+v)^m\le(1+U)^m(1+|v|)^{|m|}$ for $v\ge-U$, which follows from $1+U+v\le(1+U)(1+|v|)$ if $m\ge0$ and from $(1+U+v)(1+|v|)\ge1+U$ (for $-U\le v<0$ this is $1+U+|v|(U-|v|)\ge1+U$) if $m<0$. (iii) For $m>0$, $u^me^{-cu/2}$ is nonincreasing on $[2m/c,\infty)$, so that $u^me^{-cu}\le U^me^{-cU/2}e^{-cu/2}$ for $u\ge U$; for $m\le0$, $u^m\le U^m$; the second bound uses $u^m\le U^m$ on $[0,U]$. (iv) follows from $u^{2/\alpha-1}(1+u^{4/\alpha})^{-s}\le u^{m_0}$ for $u\ge1$, from $1/2\le u/(1+u)\le1$, and from $1+u^{4/\alpha}\le(1+u)^{4/\alpha}$; for $u<1$ the left-hand side of the first inequality is at most $1\le2^{|m_0|}(1+u)^{m_0}$.
\end{proof}

\begin{lemma}\label{lem:integrals}
Let $x\in[0,L)$ and $U\ge1$. Then the following estimates hold.
\begin{enumerate}
\item $I_x(U)\le\dfrac{2\Cw^2}{\alpha G(x)}\,U^{2/\alpha-1}e^{2G(x)U}$, and $I^{(1)}_x(U):=\int_{u\le U}|\partial_xP(x,\eta)|^2\dd\eta$ satisfies $I^{(1)}_x(U)\le\dfrac{8C_1^2}{\alpha G(x)}\,U^{2/\alpha+1}e^{2G(x)U}$.
\item If $0<x<L$ and $U\ge\max\{1,(m_0+2)^+/(\theta(x)G_0)\}$, then
\begin{gather*}
J_x(U)\le\frac{4\Cs^2}{\alpha\theta(x)G_0}\,U^{m_0}e^{-2\theta(x)G_0U},\\
J^{(1)}_x(U):=\int_{u>U}|Q_1|^2\ws^2\dd\eta\le\frac{16C_2^2}{\alpha\theta(x)G_0}\,U^{m_0+2}e^{-2\theta(x)G_0U}.
\end{gather*}
\item If $s>1/2$, then $J_0(U)\le\frac{2}{2s-1}U^{-2\epsilon_0}$; if $s>(1+\alpha)/2$, then $J^{(1)}_0(U)\le\frac{8C_2^2}{2s-1-\alpha}U^{-2\epsilon_1}$.
\end{enumerate}
\end{lemma}

\begin{proof}
(i) Lemma~\ref{lem:growth}\,(ii), Lemma~\ref{lem:calc}\,(i) and (iii) give $I_x(U)\le\frac4\alpha\Cw^2\int_0^Ue^{2G(x)u}u^{2/\alpha-1}\dd u\le\frac{4\Cw^2}{\alpha}\frac{U^{2/\alpha-1}e^{2G(x)U}}{2G(x)}$, where $G(x)>0$ because $x<L$ and $2/\alpha-1>0$. For the flux we use Lemma~\ref{lem:growth}\,(iv) and $(1+u)^2\le(1+U)^2\le4U^2$.

\noindent (ii) For $u>U\ge1$ one has $\ws^2\le|\eta|^{-2s}=u^{-4s/\alpha}$. Lemma~\ref{lem:growth}\,(ii) and Lemma~\ref{lem:calc}\,(i) give $J_x(U)\le\frac4\alpha\Cs^2\int_U^\infty e^{-2\theta G_0u}u^{m_0}\dd u$, and Lemma~\ref{lem:calc}\,(iii) with $c=2\theta G_0$ yields the first bound. For the flux, Lemma~\ref{lem:growth}\,(iv) and $(1+u)^2\le4u^2$ give the exponent $m_0+2$ and the factor $4C_2^2$.

\noindent (iii) One has $J_0(U)\le2\int_{U^{2/\alpha}}^\infty\eta^{-2s}\dd\eta=\frac{2}{2s-1}\big(U^{2/\alpha}\big)^{1-2s}$. For the flux, $|Q_1(0,\eta)|^2\le C_2^2(1+u)^2\le4C_2^2|\eta|^\alpha$ for $u\ge1$, and $2\int_{U^{2/\alpha}}^\infty\eta^{\alpha-2s}\dd\eta=\frac{2}{2s-1-\alpha}\big(U^{2/\alpha}\big)^{1+\alpha-2s}$.
\end{proof}

\begin{proof}[Proof of Lemma~\ref{lem:Bx}]
Both functions $B_x$ and $B_x^{(1)}$ are nondecreasing in $a$ and $b$, because they are infima of nondecreasing functions. Put $X:=b/a$.

\noindent (i) Let $0<x<L$, $\theta=\theta(x)$, and $U:=\mathfrak u(X)$ from \eqref{eq:udelta}. Choose $X_0\ge X_1$ so large that $U\ge\max\{1,(m_0+2)^+/(\theta G_0)\}$ for $X\ge X_0$. By Lemma~\ref{lem:integrals}\,(i)--(ii) and $G(x)=(1-\theta)G_0$,
\[
\sqrt{2\pi}\,B_x(a,b)\le a\,I_x(U)^{1/2}+b\,J_x(U)^{1/2}\le C\,U^{1/\alpha-1/2}\Big[a\,e^{(1-\theta)G_0U}+b\,U^{-2s/\alpha}e^{-\theta G_0U}\Big].
\]
Since $e^{G_0U}=XU^{-2s/\alpha}$, one has $a\,e^{(1-\theta)G_0U}=a^\theta b^{1-\theta}U^{-2s(1-\theta)/\alpha}$ and $b\,U^{-2s/\alpha}e^{-\theta G_0U}=b\,X^{-\theta}U^{2s\theta/\alpha-2s/\alpha}=a^\theta b^{1-\theta}U^{-2s(1-\theta)/\alpha}$. Hence $B_x(a,b)\le Ca^\theta b^{1-\theta}U^{\varsigma_0(x)}$. Finally, $(2G_0)^{-1}\ln X\le U\le G_0^{-1}\ln X$, so that $U^{\varsigma_0}\le C(\ln X)^{\varsigma_0}$ for either sign of $\varsigma_0$. For the flux, the same computation with $I^{(1)}_x$ and $J^{(1)}_x$ produces the additional factor $U$, which gives the exponent $\varsigma_1(x)$.

\noindent (ii) Let $x=0$ and $U:=(2G_0)^{-1}\ln X$, which is at least $1$ for $X\ge X_0:=e^{2G_0}$. By Lemma~\ref{lem:integrals}\,(i) and (iii),
\[
\sqrt{2\pi}\,B_0(a,b)\le C\Big[a\,e^{G_0U}U^{1/\alpha-1/2}+b\,U^{-\epsilon_0}\Big]=C\,b\Big[X^{-1/2}U^{1/\alpha-1/2}+U^{-\epsilon_0}\Big]\le C\,b\,(\ln X)^{-\epsilon_0},
\]
because $a\,e^{G_0U}=aX^{1/2}=bX^{-1/2}$ and $X^{-1/2}(\ln X)^{1/\alpha-1/2+\epsilon_0}$ is bounded for $X\ge e$. The flux is treated in the same way with the exponent $1/\alpha+1/2$ in the first term and $\epsilon_1$ in the second.
\end{proof}

\begin{lemma}\label{lem:SA}
Let $k\ge1$, let $K$, $\bar q$, $C_r$ be as in \eqref{eq:Kq}, and put $S_k(x):=\nrm{q_kP(x,\cdot)}$, $S^{(1)}_k(x):=\nrm{q_k\partial_xP(x,\cdot)}$, $A_k(x):=\nrm{r_kQ(x,\cdot)\ws}$ and $A^{(1)}_k(x):=\nrm{r_kQ_1(x,\cdot)\ws}$. Then, with constants depending on $x$, the following estimates hold.
\begin{enumerate}
\item For $x\in[0,L)$: $S_k(x)\le C\,K^{(1-\theta(x))/2}(1+\ln K)^{1/\alpha-1/2}$ and $S^{(1)}_k(x)\le C\,K^{(1-\theta(x))/2}(1+\ln K)^{1/\alpha+1/2}$.
\item For $x\in(0,L)$: $A_k(x)\le C\,K^{-\theta(x)/2}(1+\ln K)^{m_0/2}$ and $A^{(1)}_k(x)\le C\,K^{-\theta(x)/2}(1+\ln K)^{m_0/2+1}$.
\item For $x=0$: $A_k(0)\le C(1+\ln K)^{-\epsilon_0}$ if $s>1/2$, and $A^{(1)}_k(0)\le C(1+\ln K)^{-\epsilon_1}$ if $s>(1+\alpha)/2$.
\end{enumerate}
\end{lemma}

\begin{proof}
Put $U_K:=(2G_0)^{-1}\ln K\ge0$ and $v:=u-U_K$; note that $1+U_K\le C(1+\ln K)$ and $e^{2G_0U_K}=K$. By Lemma~\ref{lem:growth}\,(i), $\omega\Cw^{-2}e^{-2G_0u}\le\lambda\le\omega\Cs^2e^{-2G_0u}$; hence $K\lambda\le\omega\Cs^2e^{-2G_0v}$ and $(K\lambda)^{-1}\le\omega^{-1}\Cw^2e^{2G_0v}$, and \eqref{eq:qr} gives
\begin{equation}\label{eq:qrv}
q_k^2\le\bar q^2\min\{1,\omega^2\Cs^4e^{-4G_0v}\},\qquad r_k^2\le\min\{1,C_r^2\omega^{-1}\Cw^2e^{2G_0v}\}.
\end{equation}

\noindent (i) Since $G(x)=(1-\theta)G_0$, Lemma~\ref{lem:growth}\,(ii) gives $|P(x,\eta)|^2\le\Cw^2K^{1-\theta}e^{2(1-\theta)G_0v}$. Hence $|q_kP(x,\eta)|^2\le\bar q^2\Cw^2K^{1-\theta}\Pi_1(v)$ with
\[
\Pi_1(v):=\min\{1,\omega^2\Cs^4e^{-4G_0v}\}e^{2(1-\theta)G_0v}\le\max\{1,\omega^2\Cs^4\}\min\{e^{2(1-\theta)G_0v},e^{-2(1+\theta)G_0v}\}.
\]
Because $\theta<1$, Lemma~\ref{lem:calc}\,(i)--(ii) applies with $u^{2/\alpha-1}\le(1+u)^{2/\alpha-1}$, and it yields $S_k(x)^2\le CK^{1-\theta}(1+U_K)^{2/\alpha-1}$. For the flux, Lemma~\ref{lem:growth}\,(iv) adds the factor $(1+u)^2$, which raises the exponent of $1+U_K$ by $2$.

\noindent (ii) Lemma~\ref{lem:growth}\,(ii) gives $|Q(x,\eta)|^2\le\Cs^2K^{-\theta}e^{-2\theta G_0v}$. Hence $|r_kQ|^2\ws^2\le\Cs^2K^{-\theta}\Pi_2(v)(1+u^{4/\alpha})^{-s}$, where
\[
\Pi_2(v):=\min\{1,C_r^2\omega^{-1}\Cw^2e^{2G_0v}\}e^{-2\theta G_0v}\le\max\{1,C_r^2\omega^{-1}\Cw^2\}\min\{e^{2(1-\theta)G_0v},e^{-2\theta G_0v}\};
\]
both exponents are positive because $0<\theta<1$. Lemma~\ref{lem:calc}\,(i), (iv) and (ii) yield $A_k(x)^2\le CK^{-\theta}(1+U_K)^{m_0}$. For the flux, the factor $(1+u)^2$ from Lemma~\ref{lem:growth}\,(iv) raises the exponent by $2$.

\noindent (iii) Here $Q=1$. On $\{u\le U_K/2\}$, \eqref{eq:qrv} gives $r_k^2\le C_r^2\omega^{-1}\Cw^2e^{-G_0U_K}=CK^{-1/2}$, and therefore $\int_{u\le U_K/2}r_k^2\ws^2\le CK^{-1/2}\nrm{\ws}^2$, which is finite for $s>1/2$. On $\{u>U_K/2\}$ one has $r_k^2\le1$, and if $U_K\ge2$, Lemma~\ref{lem:integrals}\,(iii) gives $\int_{u>U_K/2}\ws^2\le C U_K^{-2\epsilon_0}$. Hence $A_k(0)^2\le C[K^{-1/2}+(1+\ln K)^{-2\epsilon_0}]\le C(1+\ln K)^{-2\epsilon_0}$ for $U_K\ge2$; for $U_K<2$ the trivial bound $A_k(0)\le\nrm{\ws}$ suffices, because $\ln K<4G_0$. For the flux, $\ws^2$ is replaced by $|Q_1(0,\cdot)|^2\ws^2\le C_2^2(1+u)^2\ws^2$, which is integrable for $s>(1+\alpha)/2$, and Lemma~\ref{lem:integrals}\,(iii) is used for the tail.
\end{proof}

\begin{proof}[Proof of Corollary~\ref{cor:optimal}\,(i)]
Put $Y:=(\varrho/\delta)\Lg^{-2s/\alpha}$ and let $K:=k(\delta)$ for Landweber iteration and $K:=k(\delta)^2$ for the accelerated iteration. For $\Lg\ge\Lg_0$ one has $Y\ge1$; hence $Y^2\le K\le4Y^2$. Moreover $\ln Y=\Lg-(2s/\alpha)\ln\Lg\in[\Lg/2,\Lg]$ for $\Lg\ge\Lg_0$, and therefore $\Lg\le1+\ln K\le3\Lg$. By Lemma~\ref{lem:SA} and $\Delta_k=(2\pi)^{-1/2}[\delta S_k+\varrho A_k]$, for $0<x<L$,
\[
\Delta_{k(\delta)}(x)\le C\Big[\delta Y^{1-\theta}+\varrho Y^{-\theta}\Lg^{-2s/\alpha}\Big]\Lg^{1/\alpha-1/2},
\]
where we used that powers of $1+\ln K$ and of $\Lg$ are comparable for either sign of the exponent. Since $\delta Y^{1-\theta}=\varrho^{1-\theta}\delta^\theta\Lg^{-2s(1-\theta)/\alpha}$ and $\varrho Y^{-\theta}\Lg^{-2s/\alpha}=\varrho^{1-\theta}\delta^\theta\Lg^{2s\theta/\alpha-2s/\alpha}$, both terms are bounded by $C\mathcal R(x)$. For $x=0$, Lemma~\ref{lem:SA} gives $\Delta_{k(\delta)}(0)\le C[\delta Y\Lg^{1/\alpha-1/2}+\varrho\Lg^{-\epsilon_0}]$, and $\delta Y\Lg^{1/\alpha-1/2}=\varrho\Lg^{-\epsilon_0-1/2}\le\varrho\Lg^{-\epsilon_0}$. The flux is treated in the same way, with the exponents raised by one; the error bounds follow from Theorem~\ref{thm:band}\,(i).
\end{proof}

\begin{lemma}[Bound on the stopping index]\label{lem:kbound}
Let $s\ge0$, $p:=2s/\alpha$ and $\tau>1$, and consider Landweber iteration or the accelerated iteration with $\beta>1$. Let $(\varphi,\psi^\delta)\in\W(\varrho,\delta)$ with $k_*\ge4$, and put $k:=k_*-1$. Then there are constants $c_*$, $X_2$ and $C$ such that, with $X:=c_*\varrho/((\tau-1)\delta)$,
\[
k^{1/2}(\ln k)^p<X\;\;\text{(Landweber)},\quad k(\ln k)^p<X\;\;\text{(Nesterov)},
\]
and consequently $k\le CX^2(\ln X)^{-2p}$ for Landweber iteration and $k\le CX(\ln X)^{-p}$ for the accelerated iteration whenever $X\ge X_2$.
\end{lemma}

\begin{proof}
\emph{Step 1. Weight.} Put $\Lambda:=\ln(e/\lambda)\ge1$ and $\Lambda_0:=1+\ln(\Cw^2/\omega)$. Lemma~\ref{lem:growth}\,(i) gives $\lambda\ge\omega\Cw^{-2}e^{-2G_0u}$, hence $\Lambda\le\Lambda_0+2G_0u$. If $\Lambda\ge2\Lambda_0$, then $2G_0u\ge\Lambda/2$ and $\ws\le u^{-2s/\alpha}\le(4G_0)^{p}\Lambda^{-p}$; otherwise $\ws\le1\le(2\Lambda_0)^p\Lambda^{-p}$. Therefore $\ws\le C_W\Lambda^{-p}$.

\noindent\emph{Step 2. Logarithmic supremum.} For Landweber iteration, if $\lambda\ge k^{-1/2}$, then $(1-\lambda)^k\lambda^{1/2}\Lambda^{-p}\le e^{-\sqrt k}$; if $\lambda<k^{-1/2}$, then $\Lambda>\frac12\ln k$ and $(1-\lambda)^k\lambda^{1/2}\le(2k)^{-1/2}$ by Lemma~\ref{lem:poly}\,(i). Hence $\sup_\lambda(1-\lambda)^k\lambda^{1/2}\Lambda^{-p}\le c_pk^{-1/2}(\ln k)^{-p}$. For the accelerated iteration let $\mu:=(\beta+3)/8$, so that $1/2<\mu<(\beta+1)/4$ because $\beta>1$. If $\lambda\ge1/k$, Lemma~\ref{lem:poly}\,(ii) gives $|r_k|\lambda^{1/2}\le\lambda^{1/2-\mu}C_{\beta,\mu}k^{-2\mu}\le C_{\beta,\mu}k^{-1}k^{-(\mu-1/2)}$; if $\lambda<1/k$, then $\Lambda>\ln k$ and $|r_k|\lambda^{1/2}\le C_{\beta,1/2}k^{-1}$. Hence $\sup_\lambda|r_k|\lambda^{1/2}\Lambda^{-p}\le c_{p,\beta}k^{-1}(\ln k)^{-p}$.

\noindent\emph{Step 3. Residual inequality.} By the definition of $k_*$, $\nrm{r_k(\lambda)\hpsi^\delta}>\tau\delta$. Writing $\hpsi^\delta=\hphi/P(0,\cdot)+\he$ with $\nrm{\he}\le\delta$ and using $|r_k|\le1$, we obtain $(\tau-1)\delta<\nrm{r_k(\lambda)\sigma\hphi}\le\varrho\sup_\eta|r_k(\lambda)|\sigma\ws$. Since $\sigma=(\lambda/\omega)^{1/2}$, Steps 1 and 2 yield the two displayed inequalities with $c_*:=\omega^{-1/2}C_W\max\{c_p,c_{p,\beta}\}$.

\noindent\emph{Step 4. Inversion.} Let $\xi=1/2$ (Landweber) or $\xi=1$ (Nesterov), so that $k^\xi(\ln k)^p<X$. Since $\ln k\ge1$, one has $k<X^{1/\xi}$. If $k\ge X^{1/(2\xi)}$, then $\ln k\ge(2\xi)^{-1}\ln X$, which gives $k\le(2\xi)^{p/\xi}X^{1/\xi}(\ln X)^{-p/\xi}$. If $k<X^{1/(2\xi)}$, then $k\le X^{1/\xi}(\ln X)^{-p/\xi}$ once $X^{1/(2\xi)}\ge(\ln X)^{p/\xi}$, which holds for $X\ge X_2$.
\end{proof}

\begin{lemma}\label{lem:noiseHs}
Let $k\ge1$ and let $K$ be as in \eqref{eq:Kq}. Then $\sup_{\eta\in\R}|q_k(\eta)|\,\sigma(\eta)^{-1}(1+\eta^2)^{s/2}\le C\,K^{1/2}(1+\ln K)^{2s/\alpha}$.
\end{lemma}

\begin{proof}
With $U_K$ and $v$ as in the proof of Lemma~\ref{lem:SA}, \eqref{eq:qrv}, Lemma~\ref{lem:growth}\,(i) and Lemma~\ref{lem:calc}\,(iv) give
\[
|q_k|\sigma^{-1}(1+\eta^2)^{s/2}\le\bar q\max\{1,\omega\Cs^2\}\Cw\,\min\{1,e^{-2G_0v}\}\,e^{G_0U_K}e^{G_0v}\,(1+U_K+v)^{2s/\alpha}.
\]
Here $e^{G_0U_K}=K^{1/2}$, $\min\{1,e^{-2G_0v}\}e^{G_0v}=e^{-G_0|v|}$ and $(1+U_K+v)^{2s/\alpha}\le(1+U_K)^{2s/\alpha}(1+|v|)^{2s/\alpha}$ for $v\ge-U_K$. Since $e^{-G_0|v|}(1+|v|)^{2s/\alpha}$ is bounded, the assertion follows.
\end{proof}

\begin{proof}[Proof of Theorem~\ref{thm:lower}]
Fix $t$ and a map $\mathcal M$. \emph{Reduction.} Let $\varphi\in\Hs$ be real with $\nrm{\varphi}_{\Hs}\le\varrho$ and $\nrm{T\varphi}\le\delta$. Then both pairs $(\varphi,0)$ and $(-\varphi,0)$ belong to $\W(\varrho,\delta)$ and have the same record. Since $c_{-\varphi}=-c_\varphi$, we obtain $2|c_\varphi(x,t)|\le|\mathcal M(0)-c_\varphi(x,t)|+|\mathcal M(0)+c_\varphi(x,t)|\le2e_{x,t}(\mathcal M)$. Hence it suffices to construct such $\varphi$ with $|c_\varphi(x,t)|\ge c\mathcal R(x)$, and similarly for the flux.

\noindent \emph{Concentration, $0<x<L$.} Let $U:=u_\delta=\mathfrak u(\varrho/\delta)$, so that $\delta e^{G_0U}U^{2s/\alpha}=\varrho$, and let $\Lg_0$ be so large that $U\ge1$ and $(2G_0)^{-1}\Lg\le U\le G_0^{-1}\Lg$. Put $\Sigma:=\{\eta:U\le u(\eta)\le U+1\}$; by Lemma~\ref{lem:calc}\,(i), its measure satisfies $|\Sigma|\ge\frac4\alpha U^{2/\alpha-1}$. Define $\hphi(\eta):=a\,\overline{Q(x,\eta)}\,e^{-i\eta t}\mathbf 1_\Sigma(\eta)$ with $a>0$. Since $\Sigma$ is symmetric and $Q(x,-\eta)=\overline{Q(x,\eta)}$, the function $\varphi$ is real, and $c_\varphi(x,t)=(2\pi)^{-1/2}a\int_\Sigma|Q|^2\dd\eta$. Lemma~\ref{lem:growth}\,(i)--(iii) gives, on $\Sigma$, $|Q|^2\ge c_Q^2e^{-2\theta G_0}e^{-2\theta G_0U}$, $(1+\eta^2)^s|Q|^2\le2^s(2U)^{4s/\alpha}\Cs^2e^{-2\theta G_0U}$ and $\sigma^2|Q|^2\le\Cs^4e^{-2(1+\theta)G_0U}$. We choose
\[
a:=\min\Big\{\varrho\Big(\int_\Sigma(1+\eta^2)^s|Q|^2\Big)^{-1/2},\ \delta\Big(\int_\Sigma\sigma^2|Q|^2\Big)^{-1/2}\Big\},
\]
so that $\nrm{\varphi}_{\Hs}\le\varrho$ and $\nrm{T\varphi}\le\delta$. The two expressions in the minimum are bounded below by $c\,\varrho\,U^{-2s/\alpha}e^{\theta G_0U}|\Sigma|^{-1/2}$ and by $c\,\delta e^{G_0U}e^{\theta G_0U}|\Sigma|^{-1/2}$, respectively, and these two lower bounds coincide up to constants because $\delta e^{G_0U}=\varrho U^{-2s/\alpha}$. Consequently,
\[
|c_\varphi(x,t)|\ge c\,\varrho U^{-2s/\alpha}e^{\theta G_0U}|\Sigma|^{-1/2}\,e^{-2\theta G_0U}|\Sigma|\ge c\,\varrho\,U^{-2s/\alpha}e^{-\theta G_0U}U^{1/\alpha-1/2}.
\]
Since $e^{-\theta G_0U}=(\varrho/\delta)^{-\theta}U^{2s\theta/\alpha}$, we obtain $|c_\varphi(x,t)|\ge c\,\varrho^{1-\theta}\delta^\theta U^{\varsigma_0(x)}\ge c\,\mathcal R(x)$, where $U\asymp\Lg$ was used.

\noindent \emph{Flux, $0<x<L$.} We take $\hphi:=a\,\overline{Q_1(x,\cdot)}e^{-i\eta t}\mathbf 1_\Sigma$ and enlarge $\Lg_0$ so that $U\ge u_1(x)$. Lemma~\ref{lem:growth}\,(iv)--(v) gives $|Q_1|^2\ge c_1^2U^2e^{-2\theta G_0(U+1)}$ and $|Q_1|^2\le9C_2^2U^2e^{-2\theta G_0U}$ on $\Sigma$, since $1+u\le3U$ there. The computation above then produces the additional factor $U$, and $|\partial_xc_\varphi(x,t)|\ge c\,\varrho^{1-\theta}\delta^\theta U^{\varsigma_1(x)}\ge c\,\mathcal R^{(1)}(x)$.

\noindent \emph{Inlet, $x=0$.} Let $g:=1$ for the concentration ($s>1/2$) and $g:=Q_1(0,\cdot)$ for the flux ($s>(1+\alpha)/2$). Let $U:=G_0^{-1}\ln(\Cs\varrho/\delta)$, which lies between $\max\{1,u_1(0)\}$ and $2G_0^{-1}\Lg$ for $\Lg\ge\Lg_0$, $\Sigma':=\{\eta:u(\eta)>U\}$, $W:=\int_{\Sigma'}|g|^2(1+\eta^2)^{-s}\dd\eta<\infty$ and $\hphi:=\varrho W^{-1/2}\,\overline{g}\,(1+\eta^2)^{-s}e^{-i\eta t}\mathbf 1_{\Sigma'}$. Then $\varphi$ is real, $\nrm{\varphi}_{\Hs}=\varrho$, and, since $\sigma\le\Cs e^{-G_0U}$ on $\Sigma'$, $\nrm{T\varphi}^2\le\varrho^2\sup_{\Sigma'}\sigma^2(1+\eta^2)^{-s}\le\Cs^2e^{-2G_0U}\varrho^2=\delta^2$. The value of the concentration (if $g=1$) or of the flux (if $g=Q_1(0,\cdot)$) at $(0,t)$ equals $(2\pi)^{-1/2}\varrho W^{1/2}$. On $\Sigma'$ one has $1+\eta^2\le2\eta^2$; moreover, $|g|^2\ge1$ for the concentration and $|g|^2\ge c_1(0)^2u^2=c_1(0)^2|\eta|^\alpha$ for the flux by Lemma~\ref{lem:growth}\,(v). Hence $W\ge c\int_{U^{2/\alpha}}^\infty\eta^{-2s}\dd\eta=cU^{-2\epsilon_0}$ for the concentration and $W\ge c\int_{U^{2/\alpha}}^\infty\eta^{\alpha-2s}\dd\eta=cU^{-2\epsilon_1}$ for the flux. Consequently the value is at least $c\varrho\Lg^{-\epsilon_0}$ for the concentration and $c\varrho\Lg^{-\epsilon_1}$ for the flux.
\end{proof}

\section{Implementation details}\label{app:C}

\noindent\emph{Log-moduli and filters.} Since $|P(x,\eta)|$ overflows while $q_k$ underflows for large $|\eta|$, we evaluate $\log|P(x,\eta)|=(L-\ell)\re\kappa_2+(\ell-x)\re\kappa_1+\log|\wP+\wM E(\ell-x)|$ for $x\le\ell$ and $(L-x)\re\kappa_2$ for $x\ge\ell$ (and $\log|\partial_xP|$ likewise from \eqref{eq:PE}); by \eqref{eq:bracket} no cancellation occurs. With $\log\lambda=\log\omega-2\log|P(0,\eta)|$, the Landweber filter is $\log q_k=\log(-\mathrm{expm1}(k\,\mathrm{log1p}(-\lambda)))$ for $k\lambda\ge10^{-8}$ and $\log k+\log\lambda$ otherwise (relative error at most $k\lambda/2$), and $\log r_k=k\,\mathrm{log1p}(-\lambda)$; for the accelerated iteration \eqref{eq:rk} is run on the values $\lambda(\eta_i)$, which is stable because $|r_k|\le1$.

\noindent\emph{Half-widths and discretisation.} On nodes $0<u_1<\dots<u_M$ with weights $h_i$, $\eta_i=u_i^{2/\alpha}$, $a_i=\log|P(0,\eta_i)|$ and $b_i=\log|P(x,\eta_i)|$ (or $\log|\partial_xP|$), we form $S_k^2=\frac4\alpha\sum_ih_ie^{2(\log q_k+b_i)}u_i^{2/\alpha-1}$ and $A_k^2=\frac4\alpha\sum_ih_ie^{2(\log|r_k|+b_i-a_i)}(1+u_i^{4/\alpha})^{-s}u_i^{2/\alpha-1}$, add the explicit tail bounds of Lemma~\ref{lem:integrals} beyond $u_M$, so that the reported values remain upper bounds, and set $\Delta_k(x)=(2\pi)^{-1/2}(\delta S_k+\varrho A_k)$; the integrals in $B_x$ and \eqref{eq:Eopt} are treated alike. The cost is $O(M|\mathcal K|)$ for a list $\mathcal K$ of Landweber indices and $O(M\max\mathcal K)$ for the accelerated iteration. The record is sampled at $N$ equispaced instants of $[-T_0,T_0)$, residuals are evaluated by the discrete Parseval identity with the noise level measured in the same norm, and Algorithm~\ref{alg:main} costs $O(N\log N+N\log k_*+mN\log N)$ in its spectral branch and $O(k_*N\log N)$ with FFT multipliers in its forward--adjoint branch. Window length and $N$ are chosen such that doubling them changes no reported digit.


\section*{Declarations of interest}
The authors have no relevant financial or non-financial interests to disclose.

\section*{Data availability}
No external data were used. 


\section*{Declaration of generative AI and AI-assisted technologies in the writing process}
No generative AI or AI-assisted technologies were used in the writing of this work.


\begin{thebibliography}{99}
\bibitem{AdamsGelhar1992}
E.E.~Adams, L.W.~Gelhar, Field study of dispersion in a heterogeneous aquifer: 2. Spatial moments analysis, Water Resour. Res. 28 (1992) 3293--3307. \url{https://doi.org/10.1029/92WR01757}

\bibitem{Benson2000a}
D.A.~Benson, S.W.~Wheatcraft, M.M.~Meerschaert, Application of a fractional advection-dispersion equation, Water Resour. Res. 36 (2000) 1403--1412. \url{https://doi.org/10.1029/2000WR900031}

\bibitem{Berkowitz2006}
B.~Berkowitz, A.~Cortis, M.~Dentz, H.~Scher, Modeling non-Fickian transport in geological formations as a continuous time random walk, Rev. Geophys. 44 (2006) RG2003. \url{https://doi.org/10.1029/2005RG000178}

\bibitem{BorweinErdelyi1995}
P.~Borwein, T.~Erd\'elyi, Polynomials and Polynomial Inequalities, Graduate Texts in Mathematics, vol.~161, Springer, New York, 1995. \url{https://doi.org/10.1007/978-1-4612-0793-1}

\bibitem{Brakhage1987}
H.~Brakhage, On ill-posed problems and the method of conjugate gradients, in: H.W.~Engl, C.W.~Groetsch (Eds.), Inverse and Ill-Posed Problems, Academic Press, Boston, 1987, pp.~165--175.

\bibitem{Carasso1982}
A.~Carasso, Determining surface temperatures from interior observations, SIAM J. Appl. Math. 42 (1982) 558--574. \url{https://doi.org/10.1137/0142040}

\bibitem{Carr2020}
E.J.~Carr, New semi-analytical solutions for advection-dispersion equations in multilayer porous media, Transp. Porous Media 135 (2020) 39--58. \url{https://doi.org/10.1007/s11242-020-01468-z}

\bibitem{ChambolleDossal2015}
A.~Chambolle, C.~Dossal, On the convergence of the iterates of the ``fast iterative shrinkage/thresholding algorithm'', J. Optim. Theory Appl. 166 (2015) 968--982. \url{https://doi.org/10.1007/s10957-015-0746-4}

\bibitem{CooleyTukey1965}
J.W.~Cooley, J.W.~Tukey, An algorithm for the machine calculation of complex Fourier series, Math. Comput. 19 (1965) 297--301. \url{https://doi.org/10.1090/S0025-5718-1965-0178586-1}

\bibitem{EggerNeubauer2005}
H.~Egger, A.~Neubauer, Preconditioning Landweber iteration in Hilbert scales, Numer. Math. 101 (2005) 643--662. \url{https://doi.org/10.1007/s00211-005-0622-5}

\bibitem{Elden1987}
L.~Eld\'en, Approximations for a Cauchy problem for the heat equation, Inverse Probl. 3 (1987) 263--273. \url{https://doi.org/10.1088/0266-5611/3/2/009}

\bibitem{EHN1996}
H.W.~Engl, M.~Hanke, A.~Neubauer, Regularization of Inverse Problems, Mathematics and Its Applications, vol.~375, Kluwer, Dordrecht, 1996. \url{https://doi.org/10.1007/978-94-009-1740-8}

\bibitem{Fridman1956}
V.M.~Fridman, Method of successive approximations for a Fredholm integral equation of the first kind, Usp. Mat. Nauk 11~(1) (1956) 233--234 (in Russian).

\bibitem{Hanke1991}
M.~Hanke, Accelerated Landweber iterations for the solution of ill-posed equations, Numer. Math. 60 (1991) 341--373. \url{https://doi.org/10.1007/BF01385727}

\bibitem{HankeNeubauerScherzer1995}
M.~Hanke, A.~Neubauer, O.~Scherzer, A convergence analysis of the Landweber iteration for nonlinear ill-posed problems, Numer. Math. 72 (1995) 21--37. \url{https://doi.org/10.1007/s002110050158}

\bibitem{HaoReinhardt1997}
D.N.~H\`ao, H.-J.~Reinhardt, On a sideways parabolic equation, Inverse Probl. 13 (1997) 297--309. \url{https://doi.org/10.1088/0266-5611/13/2/007}

\bibitem{Hohage2000}
T.~Hohage, Regularization of exponentially ill-posed problems, Numer. Funct. Anal. Optim. 21 (2000) 439--464. \url{https://doi.org/10.1080/01630560008816965}

\bibitem{HuangLiu2005}
F.~Huang, F.~Liu, The time fractional diffusion equation and the advection-dispersion equation, ANZIAM J. 46 (2005) 317--330. \url{https://doi.org/10.1017/S1446181100008282}

\bibitem{HubmerRamlau2017}
S.~Hubmer, R.~Ramlau, Convergence analysis of a two-point gradient method for nonlinear ill-posed problems, Inverse Probl. 33 (2017) 095004. \url{https://doi.org/10.1088/1361-6420/aa7ac7}

\bibitem{KNS2008}
B.~Kaltenbacher, A.~Neubauer, O.~Scherzer, Iterative Regularization Methods for Nonlinear Ill-Posed Problems, Radon Series on Computational and Applied Mathematics, vol.~6, De Gruyter, Berlin, 2008. \url{https://doi.org/10.1515/9783110208276}

\bibitem{Kindermann2021}
S.~Kindermann, Optimal-order convergence of Nesterov acceleration for linear ill-posed problems, Inverse Probl. 37 (2021) 065002. \url{https://doi.org/10.1088/1361-6420/abf5bc}

\bibitem{Kirsch2021}
A.~Kirsch, An Introduction to the Mathematical Theory of Inverse Problems, 3rd edn., Applied Mathematical Sciences, vol.~120, Springer, Cham, 2021. \url{https://doi.org/10.1007/978-3-030-63343-1}

\bibitem{KozlovMazyaFomin1991}
V.A.~Kozlov, V.G.~Maz'ya, A.V.~Fomin, An iterative method for solving the Cauchy problem for elliptic equations, USSR Comput. Math. Math. Phys. 31 (1991) 45--52.

\bibitem{Landweber1951}
L.~Landweber, An iteration formula for Fredholm integral equations of the first kind, Am. J. Math. 73 (1951) 615--624. \url{https://doi.org/10.2307/2372313}

\bibitem{Leij1991}
F.J.~Leij, J.H.~Dane, M.Th.~van Genuchten, Mathematical analysis of one-dimensional solute transport in a layered soil profile, Soil Sci. Soc. Am. J. 55 (1991) 944--953. \url{https://doi.org/10.2136/sssaj1991.03615995005500040008x}

\bibitem{LeijvanGenuchten1995}
F.J.~Leij, M.Th.~van Genuchten, Approximate analytical solutions for solute transport in two-layer porous media, Transp. Porous Media 18 (1995) 65--85. \url{https://doi.org/10.1007/BF00620660}

\bibitem{LiuHuangJin2025}
D.~Liu, Q.~Huang, Q.~Jin, A revisit on Nesterov acceleration for linear ill-posed problems, J. Complex. 87 (2025) 101920. \url{https://doi.org/10.1016/j.jco.2024.101920}

\bibitem{LiuAnh2003}
F.~Liu, V.V.~Anh, I.~Turner, P.~Zhuang, Time fractional advection-dispersion equation, J. Appl. Math. Comput. 13 (2003) 233--245. \url{https://doi.org/10.1007/BF02936089}

\bibitem{LiuDeng2011}
J.-B.~Liu, Y.-J.~Deng, A modified Landweber iteration for general sideways parabolic equations, Acta Math. Appl. Sin. Engl. Ser. 27 (2011) 727--738. \url{https://doi.org/10.1007/s10255-011-0104-8}

\bibitem{LiuFeng2019}
S.~Liu, L.~Feng, Filter regularization method for a time-fractional inverse advection-dispersion problem, Adv. Differ. Equ. 2019 (2019) 222. \url{https://doi.org/10.1186/s13662-019-2155-8}

\bibitem{MathePereverzev2003}
P.~Math\'e, S.V.~Pereverzev, Geometry of linear ill-posed problems in variable Hilbert scales, Inverse Probl. 19 (2003) 789--803. \url{https://doi.org/10.1088/0266-5611/19/3/319}

\bibitem{MeerschaertSikorskii2011}
M.M.~Meerschaert, A.~Sikorskii, Stochastic Models for Fractional Calculus, De Gruyter Studies in Mathematics, vol.~43, De Gruyter, Berlin, 2011. \url{https://doi.org/10.1515/9783110258165}

\bibitem{MelkmanMicchelli1979}
A.A.~Melkman, C.A.~Micchelli, Optimal estimation of linear operators in Hilbert spaces from inaccurate data, SIAM J. Numer. Anal. 16 (1979) 87--105. \url{https://doi.org/10.1137/0716007}

\bibitem{MetzlerKlafter2000}
R.~Metzler, J.~Klafter, The random walk's guide to anomalous diffusion: a fractional dynamics approach, Phys. Rep. 339 (2000) 1--77. \url{https://doi.org/10.1016/S0370-1573(00)00070-3}

\bibitem{MontrollWeiss1965}
E.W.~Montroll, G.H.~Weiss, Random walks on lattices. II, J. Math. Phys. 6 (1965) 167--181. \url{https://doi.org/10.1063/1.1704269}

\bibitem{Morozov1966}
V.A.~Morozov, On the solution of functional equations by the method of regularization, Sov. Math. Dokl. 7 (1966) 414--417.

\bibitem{Murio2007}
D.A.~Murio, Stable numerical solution of a fractional-diffusion inverse heat conduction problem, Comput. Math. Appl. 53 (2007) 1492--1501. \url{https://doi.org/10.1016/j.camwa.2006.05.027}

\bibitem{Nesterov1983}
Yu.E.~Nesterov, A method of solving a convex programming problem with convergence rate $O(1/k^2)$, Sov. Math. Dokl. 27 (1983) 372--376.

\bibitem{Neubauer2000}
A.~Neubauer, On Landweber iteration for nonlinear ill-posed problems in Hilbert scales, Numer. Math. 85 (2000) 309--328. \url{https://doi.org/10.1007/s002110050487}

\bibitem{Neubauer2017}
A.~Neubauer, On Nesterov acceleration for Landweber iteration of linear ill-posed problems, J. Inverse Ill-Posed Probl. 25 (2017) 381--390. \url{https://doi.org/10.1515/jiip-2016-0060}

\bibitem{Quan2021}
Q.~Pham Hoang, Recovering the aqueous concentration in a multi-layer porous media, Comput. Math. Appl. 100 (2021) 83--98. \url{https://doi.org/10.1016/j.camwa.2021.08.025}

\bibitem{Podlubny1999}
I.~Podlubny, Fractional Differential Equations, Mathematics in Science and Engineering, vol.~198, Academic Press, San Diego, 1999.

\bibitem{RodrigoWorthy2016}
M.R.~Rodrigo, A.L.~Worthy, Solution of multilayer diffusion problems via the Laplace transform, J. Math. Anal. Appl. 444 (2016) 475--502. \url{https://doi.org/10.1016/j.jmaa.2016.06.042}

\bibitem{ScherMontroll1975}
H.~Scher, E.W.~Montroll, Anomalous transit-time dispersion in amorphous solids, Phys. Rev. B 12 (1975) 2455--2477. \url{https://doi.org/10.1103/PhysRevB.12.2455}

\bibitem{Schumer2003}
R.~Schumer, D.A.~Benson, M.M.~Meerschaert, B.~Baeumer, Fractal mobile/immobile solute transport, Water Resour. Res. 39 (2003) 1296. \url{https://doi.org/10.1029/2003WR002141}

\bibitem{SeidmanElden1990}
T.I.~Seidman, L.~Eld\'en, An `optimal filtering' method for the sideways heat equation, Inverse Probl. 6 (1990) 681--696. \url{https://doi.org/10.1088/0266-5611/6/4/013}

\bibitem{SuBoydCandes2016}
W.~Su, S.~Boyd, E.J.~Cand\`es, A differential equation for modeling Nesterov's accelerated gradient method: theory and insights, J. Mach. Learn. Res. 17~(153) (2016) 1--43. \url{https://jmlr.org/papers/v17/15-084.html}

\bibitem{Vainikko1987}
G.~Vainikko, On the optimality of methods for ill-posed problems, Z. Anal. Anwend. 6 (1987) 351--362. \url{https://doi.org/10.4171/ZAA/256}

\bibitem{VainikkoVeretennikov1986}
G.M.~Vainikko, A.Yu.~Veretennikov, Iteration Procedures in Ill-Posed Problems, Nauka, Moscow, 1986 (in Russian).

\bibitem{Yang2017}
F.~Yang, X.~Liu, X.-X.~Li, C.-Y.~Ma, Landweber iterative regularization method for identifying the unknown source of the time-fractional diffusion equation, Adv. Differ. Equ. 2017 (2017) 388. \url{https://doi.org/10.1186/s13662-017-1423-8}

\bibitem{ZhangBensonReeves2009}
Y.~Zhang, D.A.~Benson, D.M.~Reeves, Time and space nonlocalities underlying fractional-derivative models: distinction and literature review of field applications, Adv. Water Resour. 32 (2009) 561--581. \url{https://doi.org/10.1016/j.advwatres.2009.01.008}

\bibitem{ZhangZhangGuo2025}
Z.~Zhang, Y.X.~Zhang, S.~Guo, Nesterov acceleration-based iterative method for backward problem of distributed-order time-fractional diffusion equation, Math. Methods Appl. Sci. 48 (2025) 1877--1900. \url{https://doi.org/10.1002/mma.10415}

\bibitem{ZhaoLiu2016}
J.~Zhao, S.~Liu, An optimal filtering method for a time-fractional inverse advection-dispersion problem, J. Inverse Ill-Posed Probl. 24 (2016) 51--58. \url{https://doi.org/10.1515/jiip-2013-0081}

\bibitem{ZhengWei2010}
G.H.~Zheng, T.~Wei, Spectral regularization method for the time fractional inverse advection-dispersion equation, Math. Comput. Simul. 81 (2010) 37--51. \url{https://doi.org/10.1016/j.matcom.2010.06.017}

\bibitem{ZhengWei2011}
G.H.~Zheng, T.~Wei, A new regularization method for the time fractional inverse advection-dispersion problem, SIAM J. Numer. Anal. 49 (2011) 1972--1990. \url{https://doi.org/10.1137/100783042}

\end{thebibliography}
\end{document}